\documentclass[11pt]{article}
\usepackage[T1]{fontenc}
\usepackage{lmodern}
\usepackage[margin=1in]{geometry}
\usepackage{amsmath,amssymb,amsthm,mathtools}
\usepackage{enumitem,iftex}
\ifPDFTeX\usepackage{microtype}\fi
\usepackage[hidelinks]{hyperref}

\newtheorem{theorem}{Theorem}[section]
\newtheorem{lemma}[theorem]{Lemma}
\newtheorem{proposition}[theorem]{Proposition}
\newtheorem{corollary}[theorem]{Corollary}
\theoremstyle{definition}

\newtheorem{conjecture}[theorem]{Conjecture}
\newtheorem{question}[theorem]{Question}
\theoremstyle{remark}

\newcommand{\tchi}{\vec{\chi}}
\newcommand{\lchi}{\chi_\ell}
\newcommand{\atr}{\vec{\alpha}}
\newcommand{\Pow}[2]{{#1}^{\circ #2}}
\newcommand{\ind}{\hookrightarrow}
\newcommand{\rev}{\mathrm{rev}}
\newcommand{\dom}{\operatorname{dom}}

\newcommand{\sd}{\operatorname{sd}}
\newcommand{\E}{\mathbb E}
\newcommand{\Prob}{\mathbb P}
\newcommand{\cH}{\mathcal H}
\newcommand{\cL}{\mathcal L}
\newcommand{\chH}{\chi_H}
\newcommand{\eps}{\varepsilon}
\newcommand{\downset}{\mathord{\downarrow}}
\DeclareMathOperator{\Rea}{Re}
\setlist{itemsep=2pt,topsep=4pt}
\hypersetup{
  pdftitle={Coloring, complete pairs, and domination in tournaments},
  pdfauthor={Guantao Chen and Shengze Wang},
  pdfsubject={MSC 2020: 05C20, 05C15, 05C35, 05C69},
  pdfkeywords={tournaments, dichromatic number, complete pairs, domination,
    poset tournaments, local chromatic number, substitution}
}

\title{Coloring, complete pairs, and domination\\in tournaments}
\author{Guantao Chen \qquad Shengze Wang\\[5pt]
  \normalsize Department of Mathematics and Statistics, Georgia State University\\
  \normalsize Atlanta, GA 30303, USA}
\date{}

\begin{document}
\maketitle

\begin{abstract}
We study the structures forced by large chromatic number or large
domination number in a tournament. We construct tournaments of arbitrarily
large chromatic number in which every complete pair has a side of
chromatic number at most three. The same construction gives triangle-free
graphs of arbitrarily large chromatic number in which every anticomplete
pair has a side of chromatic number at most six. In contrast, a tournament
occurs in every tournament of sufficiently large domination number if and
only if it admits an ordering in which the forward arcs form a transitive
relation. We prove this characterization by a finite fixed-point argument
and a sampling lemma for partially ordered sets. It also characterizes
the nontransitive tournaments $H$ for which large $H$-free chromatic
number forces large $H$-free chromatic number in an out-neighborhood.
Finally, we show that the bounded local partition conjecture for
$S_t$-free tournaments holds exactly for $t\le3$ and obtain sharp
bounds for iterated substitutions.


\end{abstract}

\section{Introduction}
\label{sec:introduction}

\subsection{Definitions}

All graphs and tournaments are finite. A \emph{tournament} is an
orientation of a complete graph. We write $u\to v$ if the arc between
$u$ and $v$ is directed from $u$ to $v$, and $N_T^+(v)$ and $N_T^-(v)$
for the out-neighborhood and in-neighborhood of $v$ in $T$.
For $X\subseteq V(T)$ let $T[X]$ denote the induced subtournament.
We write $H\ind T$ when $T$ contains an induced copy of $H$, and say
that $T$ is \emph{$H$-free} otherwise.

A tournament is \emph{transitive} if its vertices can be ordered so that
every arc points forward. Equivalently, it contains no cyclic triangle
$C_3$. The \emph{chromatic number} (or \emph{dichromatic number})
$\tchi(T)$ of a tournament $T$ is the minimum number of transitive sets in a partition of
$V(T)$. We abbreviate $\tchi(T[X])$ to $\tchi(X)$ when the tournament
is clear. More generally, for a nontransitive tournament $H$, let
$\chH(T)$ be the minimum number of $H$-free sets in a partition of $V(T)$.
Thus $\chi_{C_3}(T)=\tchi(T)$. For a graph $G$ we use $\chi(G)$ for
its ordinary chromatic number.

Disjoint sets $A,B$ form a \emph{complete pair} $(A,B)$ if $a\to b$
for every $a\in A$ and $b\in B$. We write $A\Rightarrow B$ and also
use this notation for the directed join of two tournaments. In a graph
two disjoint sets are \emph{anticomplete} if there is no edge between
them. Let $\Delta(A,B,C)$ denote the tournament with three blocks
$A\Rightarrow B\Rightarrow C\Rightarrow A$. With $1$ denoting the
one-vertex tournament, define
\[
 S_1=1,\qquad S_t=\Delta(S_{t-1},S_{t-1},1)\quad(t\ge2).
\]
In particular $S_2=C_3$.

A set $D$ \emph{dominates} $T$ if every vertex outside $D$ receives
an arc from a member of $D$. The \emph{domination number} $\dom(T)$
is the minimum size of such a set. The \emph{subdomination number} is
$\sd(T)=\max_{X\subseteq V(T)}\dom(T[X])$. Write $T^{\rev}$ for the
tournament obtained by reversing every arc. A tournament $H$ is a
\emph{rebel} if $\dom(T)$ is bounded on the class of $H$-free
tournaments. It is a \emph{poset tournament} if its vertices have an
ordering $v_1,\ldots,v_n$ such that, whenever $i<j<k$,
\[
 v_i\to v_j\ \text{ and }\ v_j\to v_k\quad\Longrightarrow\quad v_i\to v_k .
\]
In other words, the forward arcs form a transitive relation.

In an ordering $\sigma=(v_1,\ldots,v_n)$ of $T$, an arc $v_j\to v_i$
with $i<j$ is a \emph{backedge}. The \emph{backedge graph} $B_\sigma(T)$
has vertex set $V(T)$ and one undirected edge for each backedge.
Following Nguyen, Scott, and Seymour~\cite{NSS}, we define the
\emph{local chromatic number} by
\[
 \lchi(T,\sigma)=\max_{v\in V(T)}\tchi\bigl(T[N_{B_\sigma(T)}(v)]\bigr),
 \qquad \lchi(T)=\min_{\sigma}\lchi(T,\sigma).
\]
Thus the neighborhood is taken in the graph, and the coloring is taken
in the tournament. We put $\tchi(\varnothing)=\lchi(\varnothing)=0$.

\subsection{Origins of the conjectures and main results}

Nguyen, Scott, and Seymour~\cite{NSS} asked what structures must occur
in a tournament of large chromatic number or large domination number.
We use the numbering of their published paper. We first describe the
two questions about complete pairs and domination, then their consequences
for coloring and partitions.

\paragraph{Complete pairs.}
El-Zahar and Erd\H{o}s~\cite{EE} asked whether, for all $t,c\ge1$,
every graph of sufficiently large chromatic number with no $t$-clique
has two anticomplete sets each of chromatic number at least $c$
(Problem~1.1). Nguyen, Scott, and Seymour~\cite{NSSElZahar} proposed
the tournament analogue. Conjecture~1.2 asserts that for every $c$
a sufficiently large $\tchi(T)$ forces a complete pair $(A,B)$ with
$\tchi(A),\tchi(B)\ge c$. Klingelhoefer and Newman~\cite{KlingelhoeferNewman2024}
proved that the two assertions are equivalent.

We answer Problem~1.1 negatively and disprove Conjecture~1.2.
For every $k\ge2$ we construct a triangle-free graph $G$ and a tournament
$T$ on the same vertex set with $\chi(G)=\tchi(T)=k$. Every anticomplete
pair of $G$ has a side of chromatic number at most six, and every
complete pair of $T$ has a side of chromatic number at most three
(Theorem~\ref{thm:layers}). We obtain both conclusions by making the
probability of a backedge depend on the distance between two layers.

\paragraph{Rebels and vertex orders.}
Chudnovsky, Kim, Liu, Seymour, and Thomass\'e~\cite{CKLST} proved that
every rebel is a poset tournament and conjectured the converse.
We prove their conjecture (Conjecture~7.2). More precisely,
Theorem~\ref{thm:rebel} shows that a fixed tournament $H$ occurs in
every tournament of sufficiently large domination number if and only
if $H$ is a poset tournament. The key step constructs compatible
distributions on common dominators indexed by a finite partially
ordered set. We then use a product Ramsey argument to obtain the
required orientations on incomparable pairs.

We disprove Conjecture~7.3. It proposes that a graph $F$
occurs as an induced subgraph of the backedge graph of every ordering
of every tournament of sufficiently large domination number exactly
when $F$ is a comparability graph, that is, a graph admitting a transitive orientation. We show that the exact class is
the permutation graphs, namely the graphs of disagreements of two
linear orders. The six-cycle distinguishes the two classes
(Theorem~\ref{thm:permutation}).

\paragraph{Consequences for domination.}
We prove Conjectures~8.7, 9.1, 9.2, 9.4, 9.5, and~9.6 as consequences
of the characterization of rebels (Corollary~\ref{cor:dom}). In
particular, rebels are closed under cyclic substitution and reversal,
and every $S_t$ is a rebel. For every $c\ge1$, large domination number
forces a subtournament of order bounded in terms of $c$ and domination
number at least $c$. It also forces a subtournament whose reverse
has domination number at least $c$. Large subdomination number forces
an out-neighborhood of subdomination number at least $c$.

\paragraph{Coloring out-neighborhoods.}
Harutyunyan et al.~\cite{HLTW} proved that bounding the chromatic
numbers of all out-neighborhoods bounds the chromatic number of the
whole tournament. Nguyen, Scott, and Seymour asked whether the same
implication holds for $\chH$ for every nontransitive $H$.
We disprove Conjecture~2.10 in general and characterize the cases
in which it holds. By Theorem~\ref{thm:H}, for a fixed nontransitive
$H$, the implication holds for all bounds if and only if $H$ is a
poset tournament.

\paragraph{Partitions with bounded local chromatic number.}
Nguyen, Scott, and Seymour proved a uniform local chromatic bound for
$S_3$-free tournaments~\cite[Theorem~12.2]{NSS}. They conjectured
that for each $t$ there are integers $K,k$ such that every $S_t$-free
tournament can be partitioned into at most $K$ parts, each of local
chromatic number at most $k$. We disprove Conjecture~13.2 for every
$t\ge4$, establishing that it holds exactly for $t\le3$
(Theorem~\ref{thm:counterexample}). Sections~\ref{sec:extraction}
and~\ref{sec:partitions} quantify this failure. In particular, a
strongly connected $S_4$-free tournament of chromatic number $h$
can have a subtournament of chromatic number $h$ and local chromatic
number at most one, even though partitioning the whole tournament
into parts of local chromatic number at most one requires
$\Omega(h)$ parts (Theorem~\ref{thm:extremal-partition}).

\paragraph{Formal verification.}
We have verified in Lean~4 the classification of unavoidable graphs
and the counterexamples to Conjecture~13.2 for all $t\ge4$.
For the latter, Lemma~\ref{lem:shift} supplies a deterministic
construction. The final section describes the scope of the
formalization and the hypotheses that remain in other arguments.

\section{Preliminaries}
\label{sec:preliminaries}

For a tournament $R$ on $\{1,\ldots,m\}$, the \emph{substitution}
$R[T_1,\ldots,T_m]$ replaces vertex $i$ by a nonempty tournament $T_i$,
called its \emph{fiber}, and sets $T_i\Rightarrow T_j$ whenever
$i\to j$ in $R$. If every fiber is a copy of $G$, we write $R[G]$.

A tournament is \emph{strongly connected}, or \emph{strong}, if every
vertex can reach every other by a directed path. Its maximal strong
induced subtournaments are its \emph{strong components}. They form a
directed join in a unique order. A nonempty set $M\subseteq V(T)$ is a
\emph{module} if every vertex outside $M$ sends arcs to all of $M$ or
receives arcs from all of $M$. Contracting the parts of a partition
into modules gives its \emph{quotient}. Write $\atr(T)$ for the maximum
size of a transitive subtournament of $T$.

\begin{lemma}
\label{lem:basic}
Both $\tchi$ and $\lchi$ are monotone under taking induced
subtournaments, invariant under arc reversal, and equal to the maximum
of their values on the two sides of a directed join.
For nonempty $T$ we have $\lchi(T)\le\tchi(T)-1$.
\end{lemma}

\begin{proof}
Restrict a coloring or an order to an induced subtournament. For
reversal, also reverse the order, preserving the backedge graph.
For a directed join, use the same palette on both sides and
concatenate optimal orders. The reverse inequalities follow by
restriction.

Concatenate the transitive orders of the classes in an optimal
coloring of $T$. A vertex has no backedge neighbor of its own
color, proving the local inequality.
\end{proof}

We use $\tchi(X\cup Y)\le\tchi(X)+\tchi(Y)$ throughout. For a cyclic
substitution with a singleton block we have the following exact count.

\begin{lemma}
\label{lem:cyclic-chromatic}
If $a,b$ are the chromatic numbers of nonempty tournaments $A,B$,
respectively, then
\[
 \tchi(\Delta(A,B,1))=\max\{a,b\}+\mathbf 1_{\{a=b\}}.
\]
In particular, $\tchi(S_t)=t$.
\end{lemma}

\begin{proof}
Color $A$ and $B$ optimally from a common palette of $\max\{a,b\}$
colors. When $a\ne b$, the singleton can use any color missing from
the smaller palette. When $a=b$, any coloring with $a$ colors uses
every color on both sides. None can be used on the singleton, since
a color meeting all three blocks contains a cyclic triangle. One
extra color suffices. Induction now gives $\tchi(S_t)=t$.
\end{proof}

We use the following special case of Nguyen, Scott, and Seymour's
Theorem~12.2~\cite{NSS}. There is an absolute integer $k_*\ge1$ such
that $\lchi(T)\le k_*$ for every $S_3$-free tournament $T$. Indeed,
$S_3=\Delta(C_3,C_3,1)$ and every $C_3$-free tournament is transitive.

For a graph $G$ with a specified order, orient all pairs forwards except
for the edges of $G$, which we orient backwards. We call the resulting
tournament the tournament of this ordered graph.

\begin{lemma}\label{lem:back}
If $T$ is the tournament of an ordered graph $G$, then
$\tchi(T[X])\le\chi(G[X])$ for every $X$. If $G$ is triangle-free,
then also $\chi(G[X])\le 2\tchi(T[X])$ and $\lchi(T)\le1$.
\end{lemma}
\begin{proof}
Each independent set is transitive. In a transitive class of $T$ a
vertex cannot have both an earlier and a later graph neighbor if $G$
is triangle-free. Indeed, the two backwards arcs would force a third
backwards arc by transitivity. Splitting the class according to whether
a vertex has an earlier neighbor gives two independent sets. Finally,
each neighborhood in a triangle-free graph is independent.
\end{proof}

\section{Complete pairs and sparse backedge graphs}
\label{sec:layers}

We construct an ordered graph of arbitrarily large girth. Its edges
serve as the backedges of a tournament. Two estimates, each on a
different scale, will control all complete and anticomplete pairs.

\begin{theorem}\label{thm:layers}
For all integers $k\ge2$ and $g\ge8$ there is an ordered graph $G$ of
girth at least $g$ whose associated tournament $T$ satisfies
\[
 \chi(G)=\tchi(T)=k,\qquad \lchi(T)\le1,\qquad
 \frac{|V(T)|}{\atr(T)}\ge\frac{k}{4}.
\]
The tournament is $S_3$-free. Every complete pair of $T$ has a side of
chromatic number at most three. Every anticomplete pair of $G$ has a
side of graph chromatic number at most six.
\end{theorem}

Fix $k,g$ and define
\[
 M_1=2^{4k},\qquad M_{h+1}=M_h^{24}\quad(1\le h<k).
\]
Take $n$ sufficiently large with $n\ge M_k^2$. Use $k$ independent
layers $V_1,\ldots,V_k$. Write $X_i=X\cap V_i$ and $x_i=|X_i|$.

\begin{lemma}\label{lem:layer}
There is a graph on these layers, with $n/2\le |V_i|\le n$ and girth
at least $g$, satisfying both conditions below.
\begin{enumerate}[label=\textup{(\roman*)}]
\item\label{it:expand} For $i<j$, every two subsets of $V_i,V_j$,
respectively, each of size at least $n/M_{j-i}$, have an edge between them.
\item\label{it:witness} If $\chi(G[X])\ge4$, there are $i<j$ such that
$\min(x_i,x_j)>n/M_{j-i+1}$.
\end{enumerate}
\end{lemma}
\begin{proof}
Start with $n$ vertices per layer and independently choose each possible
edge between layers $i<j$ with probability $p_{ij}=M_{j-i}^3/n$.
For $h=j-i$, the probability of no edge between two fixed sets of the
sizes in~\ref{it:expand} is at most
$\exp(-p_{ij}(n/M_h)^2)=\exp(-M_h n)$.
The probability of any such failure is at most $k^2 4^n e^{-M_1n}=o(1)$.

Call $X$ \emph{thin} if $\min(x_i,x_j)\le n/M_{j-i+1}$ for all $i<j$.
Thinness passes to subsets. We show that, with probability at least
$3/4$, no nonempty thin set induces minimum degree at least three.
For a fixed thin $X$ of size $m>0$, omit zero counts and set
\[
 w_i=e^k(n/x_i)^{1/3},\qquad
 Z=\prod_i\prod_{v\in X_i}w_i^{\deg_{G[X]}(v)} .
\]
For $i<j$ and $h=j-i$, thinness implies $x_ix_j\le n^2/M_h^{24}$, so
\[
 p_{ij}w_iw_j\sqrt{x_ix_j}
 =e^{2k}M_h^3(x_ix_j/n^2)^{1/6}\le e^{2k}/M_h\le1.
\]
Each present edge contributes the product of its two endpoint weights.
Independence gives
\[
 \E Z=\prod_{i<j}(1+p_{ij}(w_iw_j-1))^{x_ix_j}
 \le \exp\left(\sum_{i<j}\sqrt{x_ix_j}\right)
 \le e^{(k-1)m/2}.
\]
Minimum degree at least three would imply
$Z\ge e^{3km}\prod_i(n/x_i)^{x_i}$. There are at most
$\prod_i\binom n{x_i}\le e^m\prod_i(n/x_i)^{x_i}$ sets with this
count vector. Markov's inequality bounds the failure probability for
the entire vector by $e^{(1-5k)m/2}$. At most $k^m$ vectors have sum
$m$, since each is the count vector of a word. The sum of the resulting
bounds is
\[
 \sum_{m\ge1}(ke^{(1-5k)/2})^m<1/4
\]
as the ratio decreases for $k\ge2$ and starts at $2e^{-9/2}$.
In the absence of failure each thin set is $2$-degenerate, hence
$3$-colorable by successive deletion and reverse greedy coloring.
This proves~\ref{it:witness}.

Finally, the expected number of cycles of lengths from $3$ to $g-1$
is at most
\[
 \sum_{s=3}^{g-1}(kn)^s(M_{k-1}^3/n)^s=O_{k,g}(1).
\]
With positive probability both conditions hold and there are fewer
than $n/2$ such cycles. Delete the union of one chosen vertex per short
cycle. Both conditions persist for the induced graph at the original
thresholds, and at least half of every layer survives.
\end{proof}

\begin{proof}[Proof of Theorem~\ref{thm:layers}]
Order the graph from Lemma~\ref{lem:layer} by layers with arbitrary
ties. Lemma~\ref{lem:back} gives $\lchi(T)\le1$ and
$\tchi(T)\le\chi(G)\le k$. Each seven-vertex induced graph is a
forest, so the corresponding tournament is $2$-colorable. Since
$|V(S_3)|=7$ and $\tchi(S_3)=3$, this proves $S_3$-freeness.

A transitive set meets at most one layer in more than $n/M_1+1$
vertices. Indeed, suppose two such intersections are $U,V$, in layers
$i<j$ respectively. Read their union in its transitive order. If the
second vertex of $V$ precedes the penultimate vertex of $U$, two
vertices of $V$ beat two of $U$, giving a four-cycle in $G$. Otherwise
all but the last of $U$ precede all but the first of $V$. These two
sets are anticomplete, contradicting Lemma~\ref{lem:layer}\ref{it:expand}.
Consequently $\atr(T)\le n+(k-1)(n/M_1+1)\le2n$, giving the ratio
bound. If $k-1$ transitive classes covered $T$, one of them would have
at least $n/(2(k-1))>n/M_1+1$ vertices in each of two layers by the
pigeonhole principle. Thus $\tchi(T)=\chi(G)=k$.

Suppose $A\Rightarrow B$ with both sides of chromatic number at least
four. By Lemmas~\ref{lem:back} and~\ref{lem:layer}\ref{it:witness}
there exist $i<j$ and $\ell<r$ with
\[
 \min(|A_i|,|A_j|)>n/M_{j-i+1},\qquad
 \min(|B_\ell|,|B_r|)>n/M_{r-\ell+1}.
\]
Each of the four sets has at least two vertices. If $j>\ell$, all
pairs between $A_j$ and $B_\ell$ are edges of $G$, giving a four-cycle.
Thus $j\le\ell$, which implies
\[
 r-i\ge(j-i)+(r-\ell)\ge\max\{j-i+1,r-\ell+1\}.
\]
Now Lemma~\ref{lem:layer}\ref{it:expand} gives an edge between $A_i$
and $B_r$. Its arc points from $B_r$ to $A_i$, a contradiction.
The extra unit in the subscript in~\ref{it:witness} allows $j=\ell$.

For the graph assertion suppose $A,B$ are anticomplete and each needs
at least seven colors. For each side take the first layer at which its
prefix needs four colors. The inclusive suffix starting at that layer
also needs at least four, since the preceding strict prefix needs at
most three. Interchange $A,B$ so the first chosen layer is no later
for $A$ than for $B$. Use~\ref{it:witness} on the prefix of $A$ and
the inclusive suffix of $B$. Their two pairs of indices satisfy
$i<j\le\ell<r$. The same inequality forces an edge from $A_i$ to $B_r$
in the graph, a contradiction.
\end{proof}

\begin{lemma}\label{lem:sparse-base}
For every real $x\ge1$ there is an $S_3$-free tournament $R(x)$ with
\[
 \lchi(R(x))\le1,\qquad
 x\le\frac{|V(R(x))|}{\atr(R(x))}\le\tchi(R(x))\le Cx,
 \qquad C=5 .
\]
\end{lemma}
\begin{proof}
Apply Theorem~\ref{thm:layers} with $k=\lceil4x\rceil$. Each color
class has size at most $\atr(R(x))$.
\end{proof}

\section{Rebels and partially ordered sets}
\label{sec:rebels}

If $\dom(T)>m$, then every set of at most $m$ vertices has a common
in-neighbor, since the set fails to dominate $T$. We use this observation
both to construct the distributions below and to control their support.
Reversing a witnessing order for a poset tournament makes its backward
arcs a transitive relation.

\begin{theorem}\label{thm:rebel}
A finite tournament is a rebel if and only if it is a poset tournament.
\end{theorem}

\subsection{Necessity and the plan of the proof}

Necessity was proved by Chudnovsky et al.~\cite{CKLST}, who also
proposed the converse. See~\cite[Theorem~7.1 and Conjecture~7.2]{NSS}. We recall a direct
construction, since we will need examples with a specified domination
number. For $d\ge1$ set
\[
 a_i=(d+1)^{i-1}\quad(1\le i\le d+1),\qquad
 |\Omega|=d a_{d+1}+1 .
\]
In layer $i$ take all $a_i$-subsets of $\Omega$. Order by layers with
arbitrary ties. Orient all pairs forward except that strict containment
points from the larger set to the smaller. Denote the tournament by
$P(d)$. Its backward arcs are transitive by inclusion.

Given at most $d$ selected vertices, take a layer $t$ with none selected.
The union of the earlier selected sets has size less than $a_t$, since
for $t>1$ it has size at most $d a_{t-1}$. Add one point outside all
selected sets and extend to an $a_t$-set. It beats all earlier selections
by containment and all later selections because the added point forbids
containment. Thus $\dom(P(d))>d$. Being a poset tournament is hereditary,
so a tournament that is not a poset tournament cannot be a rebel.

For sufficiency fix a poset tournament $H$ on $[h]=\{1,\ldots,h\}$
with $h\ge2$, ordered so the backward arcs are transitive. Let $P_H$
be the strict partial order
\[
 i\prec j\quad\Longleftrightarrow\quad i<j\text{ and } j\to i
 \text{ in }H .
\]
We will embed $P_H$ as an induced subposet of a larger poset $Q$.
We sample a group at each point of $Q$ so that every member of each
group beats every member of all predecessor groups. This settles
comparable pairs. On the remaining pairs we must realize the order
of $[h]$. To do so we approximate the distribution of representatives
by a common distribution, testing only functions that are determined
on the appropriate intersection of predecessor sets.

\subsection{Compatible conditional distributions}

All probabilistic experiments below have finite sample spaces.
Let $Q$ be any finite nonempty poset. For $u\in Q$ let $D_u$ be its
strict predecessors and $\downset u=D_u\cup\{u\}$. An \emph{ideal} contains
all predecessors of each of its points. Both $\varnothing$ and $Q$
are ideals. Let $b,M$ be positive integers and suppose
\begin{equation}\label{eq:host}
 \dom(T)>b\sum_{u\in Q}M^{|\downset u|}.
\end{equation}
Write $V=V(T)$. A group is an ordered list of $b$ vertices of $T$,
allowing repetitions. For each ideal $A$ let $K_A$ be a kernel
assigning to each tuple of groups indexed by $A$ a probability measure
on $V$. We will choose all these kernels simultaneously.

For every $u\in Q$ and every $\alpha:\downset u\to[M]$ generate a group
$X_{u,\alpha}$. Process the points in a linear extension of $Q$. For
each group at $u$, draw its $b$ entries independently with distribution
\[
 K_{D_u}\big((X_{v,\alpha|_{\downset v}})_{v\in D_u}\big),
\]
using fresh independent randomness for each draw. Let $X_u$ be the
canonical group, whose index assignment is constantly one, and put
$X_A=(X_u)_{u\in A}$. After all groups have been sampled let $Y$
beat every entry in the entire experiment. Such a vertex exists by
\eqref{eq:host}. Choose the first one in a fixed order of $V$, so its
choice depends only on the set of entries.

\begin{lemma}\label{lem:kernel}
The kernels can be chosen so that for every ideal $A$ simultaneously
\begin{equation}\label{eq:kernel}
 K_A(X_A)=\cL(Y\mid X_A)\qquad\text{almost surely}.
\end{equation}
\end{lemma}
\begin{proof}
For a system of kernels $K$, write $\Prob_K$ for the law of the
experiment. Define a new system $\Phi(K)$ by
\[
 \Phi(K)_A(a)(y)=
 \Prob_K(X_A=a,Y=y)+\bigl(1-\Prob_K(X_A=a)\bigr)K_A(a)(y).
\]
For each $A,a$ the right side is nonnegative and sums to one over $y$.
Moreover, each joint probability is a polynomial in the kernel entries,
since the experiment is finite and the rule for choosing $Y$ is fixed.
Thus $\Phi$ is a continuous self-map of a finite product of probability
simplices. By Brouwer's fixed-point theorem it has a fixed point $K$.
At this point
\[
 \Prob_K(X_A=a,Y=y)=\Prob_K(X_A=a)K_A(a)(y).
\]
For inputs of positive probability this is precisely~\eqref{eq:kernel}.
At inputs of probability zero the identity imposes no restriction.
\end{proof}

Fix these kernels and write $\mu_A=K_A(X_A)$. Write $\mu_A f$ for
integration in the vertex variable. Conditional on $X_{D_u}$ the
entries of $X_u$ are independent with law $\mu_{D_u}$. In particular
they beat all predecessor entries almost surely by~\eqref{eq:kernel}.
For any ideal $C\subseteq D_u$, each such entry has conditional law
$\mu_C$ given $X_C$ by the tower property.

\begin{lemma}\label{lem:concentrate}
If $C\subseteq A$ are ideals and $f=f(X_C,x)$ takes values in $[-1,1]$,
then
\begin{equation}\label{eq:concentrate}
 \E\big[|\mu_A f-\mu_C f|\mid X_C\big]\le M^{-1/2}.
\end{equation}
\end{lemma}
\begin{proof}
We may assume $C\ne A$. For $1\le t\le M$ use the assignment on $A$
equal to one on $C$ and to $t$ on $A\setminus C$. Restricting it
to the principal ideal of each point gives a tuple $X_A(t)$ with
$X_A(1)=X_A$. Conditional on $X_C$, the $M$ tuples are identically
distributed and independent. Indeed, outside $C$ they use disjoint
fresh randomness, since the index of each point there includes its
own value $t$. The ideal property ensures that the inputs to each
draw are in its own tuple.

Permuting the $M$ labels at each coordinate outside $C$ preserves
the joint law of the array and leaves the rule defining $Y$ invariant.
Consequently~\eqref{eq:kernel} holds for each copy of $A$. Put
\[
 Z=f(X_C,Y)-\mu_C f,\qquad
 d_t=\E[Z\mid X_A(t)]=K_A(X_A(t))f-\mu_C f.
\]
Conditional on $X_C$, the $d_t$ are independent, identically distributed
and centered. Write $v=\E[d_1^2\mid X_C]$. Orthogonality and conditional
Cauchy--Schwarz give
\[
 Mv=\E\left[Z\sum_{t=1}^M d_t\,\middle|\,X_C\right]
 \le\left(\E[Z^2\mid X_C]\,Mv\right)^{1/2}\le\sqrt{Mv},
\]
since the conditional variance of $f(X_C,Y)$ is at most one. Thus
$v\le1/M$, proving~\eqref{eq:concentrate}.
\end{proof}

\begin{lemma}\label{lem:collision}
If $u,v$ are incomparable, any fixed entry of $X_u$ coincides with
any fixed entry of $X_v$ with probability at most $M^{-1/2}$.
\end{lemma}
\begin{proof}
Let $C=D_u\cap D_v$. Given $X_C$, the two tuples on $\downset u$ and
$\downset v$ are independent outside $C$ since their remaining draws use
disjoint randomness. The two entries therefore have product law
$\mu_C\otimes\mu_C$. To bound its diagonal mass, use the $M$ copies
of $\downset u$ from Lemma~\ref{lem:concentrate}. The first $u$-entry of
each copy gives, conditional on $X_C$, an independent sample from
$\mu_C$. If $p=\mu_C(\{x\})$, the event $Y=x$ forces all samples
to avoid $x$, whence
\[
 p\le(1-p)^M\le e^{-Mp}.
\]
In particular $p\le M^{-1/2}$, since otherwise $e^{-Mp}<e^{-\sqrt M}
\le M^{-1/2}$. Summing the squared masses proves the claim.
\end{proof}

\subsection{Approximating incomparable pairs}

Use the matrix $W$ with $W(x,y)=1$ if $x\to y$, $W(x,y)=0$ if
$y\to x$, and $W(x,x)=1/2$. For probability measures $\alpha,\gamma$
on $V$ and a matrix $F$ define
\begin{align*}
 \|F\|_{\square,\alpha,\gamma}
 &=\sup_{|f|,|g|\le1}\left|\int f(x)F(x,y)g(y)\,
                  d\alpha(x)d\gamma(y)\right|,\\
 B(F;\alpha,\gamma)
 &=\int\left(\int F(x,y)F(x,y')\,d\alpha(x)\right)^2
                       d\gamma(y)d\gamma(y').
\end{align*}
Expanding shows that $B$ is the average of the product around a
four-cycle, so $B(F;\alpha,\gamma)=B(F^\top;\gamma,\alpha)$. For
$|F|\le1$,
\begin{equation}\label{eq:four}
 \|F\|_{\square,\alpha,\gamma}^{4}
 \le B(F;\alpha,\gamma)\le \|F\|_{\square,\alpha,\gamma}.
\end{equation}
The first inequality follows by Cauchy--Schwarz first in $x$, then
in $(y,y')$. For the second expand the product and fix $x',y'$.
The three factors other than $F(x,y)$ give a bounded function of $x$,
a bounded function of $y$, and a scalar of absolute value at most one.

\begin{lemma}\label{lem:step}
For each probability measure $\mu$ on $V$ and $\eps>0$ there is a
partition of $V$ into at most $L=4^{\lceil1/\eps^2\rceil+1}$ parts
such that the step matrix $S$ of block averages of $W$ satisfies
\[
 \|W-S\|_{\square,\mu,\mu}\le\eps,\qquad S(x,y)+S(y,x)=1 .
\]
\end{lemma}
\begin{proof}
Use the value $1/2$ on any block involving a null part. The symmetry
identity holds for every partition. Start with one part. If the norm
bound fails, take two witnessing sign functions, possible since a
bilinear form on two cubes is extremized at vertices. Refine by both
signs, increasing the number of parts by a factor of at most four.
For the new step matrix $S'$ the inner product of $S'-S$ with the
product of the witnesses equals that of $W-S$ with the same product.
Thus $\|S'-S\|_2>\eps$ under $\mu\otimes\mu$. Orthogonality of
conditional averages increases $\|S\|_2^2$ by more than $\eps^2$.
This squared norm is at most one, proving the bound.
\end{proof}

For each ideal $C$ choose such a partition for $\mu_C$ by a
deterministic rule depending only on $X_C$. Denote the step matrix
by $S_C$, set $F_C=W-S_C$, and let $\nu_u$ be the empirical measure
of the $b$ entries at $u$, counted with multiplicity.

\begin{lemma}\label{lem:empirical}
For incomparable $u,v$ and $C=D_u\cap D_v$,
\[
 \E\|F_C\|_{\square,\nu_u,\nu_v}
 \le(\eps+4M^{-1/2}+2/b)^{1/4}.
\]
\end{lemma}
\begin{proof}
Write $A=D_u$ and $D=D_v$. Given $X_C$, the two predecessor tuples
are independent outside $C$. For fixed $y,y'$ apply
\eqref{eq:concentrate} to $f(x)=F_C(x,y)F_C(x,y')$. Replacing
$\mu_A f$ by $\mu_C f$ in its square costs at most
$2|(\mu_A-\mu_C)f|$. We may condition also on $X_D$ by the stated
independence, then integrate in $y,y'$ against $\mu_D$. Thus replacing
$\mu_A$ by $\mu_C$ in $B(F_C;\mu_A,\mu_D)$ costs at most $2/\sqrt M$
in expectation. Transposing and repeating for $\mu_D$ gives
\[
 \E B(F_C;\mu_A,\mu_D)\le\eps+4/\sqrt M
\]
by~\eqref{eq:four} and Lemma~\ref{lem:step}.

Given $X_A,X_D$, the two groups consist of independent draws with
respective laws $\mu_A,\mu_D$. In the empirical four-cycle average
the two sampled indices on at least one side coincide with probability
at most $2/b$. All other terms have the population expectation.
Exceptional terms are at most one and the population average is
nonnegative. Therefore passing to $\nu_u,\nu_v$ costs at most $2/b$
in expectation. Apply~\eqref{eq:four} and Jensen's inequality.
\end{proof}

\subsection{A simultaneous count}

Fix an induced order embedding $\phi:P_H\hookrightarrow Q$ and write
$u_i=\phi(i)$. Let $E$ consist of the pairs $(i,j)$ with $i<j$
incomparable in $P_H$. Put $C_{ij}=D_{u_i}\cap D_{u_j}$ and
$m=\binom h2$. Conditional on $X_Q$ choose independent representatives
$R_i$ with laws $\nu_{u_i}$, and independently draw $Z_1,\ldots,Z_h$
with common law $\mu_Q$. Define the unconditional expectations
\[
 a_\phi=\E\prod_{(i,j)\in E} W(R_i,R_j),\qquad
 s_\phi=\E\prod_{(i,j)\in E} S_{C_{ij}}(Z_i,Z_j).
\]

\begin{lemma}\label{lem:count}
For every such embedding,
\begin{equation}\label{eq:count}
 |a_\phi-s_\phi|\le m(\eps+4M^{-1/2}+2/b)^{1/4}
                      +hL^h(b^{-1/2}+M^{-1/2}).
\end{equation}
Moreover, the probability that the representatives give a labeled
copy of $H$ is at least $a_\phi-m/\sqrt M$.
\end{lemma}
\begin{proof}
First keep the representatives and replace the factors $W$ successively
by the corresponding step factors. Fix the array $X_Q$ and all
representatives except the endpoints of the current pair. Every other
factor depends on at most one current endpoint, so the absolute change
in the conditional average is at most the cut norm of the difference
against the two empirical measures. Lemma~\ref{lem:empirical} and
summation give the first term in~\eqref{eq:count}. This is why we
sampled whole groups before choosing representatives. Changing a
representative leaves every successor group and every partition fixed.

Next, at $u_i$ record for $x\in V$ the list of its part indices in all
partitions for pairs of $E$ incident with $i$. There are at most $L^h$
possible lists, using a fixed numbering of the parts. Each incident
ideal is contained in $D_{u_i}$, so the indicator $f(x)$ of any given
list depends only on $X_{D_{u_i}}$ and $x$. Conditional independent
sampling gives $\E|(\nu_{u_i}-\mu_{D_{u_i}})f|\le b^{-1/2}$ by the
variance bound for an average. Lemma~\ref{lem:concentrate} with
$D_{u_i}\subseteq Q$ gives
$\E|(\mu_{D_{u_i}}-\mu_Q)f|\le M^{-1/2}$.

For the fixed array the product of step factors is a $[0,1]$-valued
function of the $h$ lists. The representatives and the auxiliary
samples each give product laws on these lists. Replacing the coordinate
laws one at a time costs at most the sum of the absolute mass differences
over the lists in each coordinate. Taking expectations gives the
second term in~\eqref{eq:count}.

Comparable pairs are distinct and correctly oriented almost surely.
In the absence of collisions the product defining $a_\phi$ indicates
exactly the required orientations. Lemma~\ref{lem:collision} applies
also after averaging over the independent uniform choices of entry
indices. A union bound over the pairs proves the last assertion.
\end{proof}

\subsection{Choosing the poset}

\begin{proof}[Completion of the proof of Theorem~\ref{thm:rebel}]
Put $R=2^h$. Every tournament of order $R$ contains a transitive
$h$-set, by induction using a vertex and the larger of its two
neighborhoods. For a fixed finite number of colors there is an $N$
such that every coloring of $[N]^h$ has a monochromatic product of
$h$ two-element sets. For $h=1$ this is the pigeonhole principle.
Inductively choose the first $h-1$ side lengths large enough for
the lower-dimensional assertion. Choose the final length larger
than the number of colorings of this smaller grid. Two identical
slices give the claim by induction, and increasing all lengths to
their maximum gives a cube.

Take one color for each labeled tournament on $[R]$ and fix the
resulting $N$. Use $Q=[N]^h$ with the coordinatewise order. If
$u,v$ are incomparable, their common strict predecessor set is
$\downset z$ where $z$ is their coordinatewise minimum, which is strictly
below both.

Conditional on $X_Q$, draw $Y_1,\ldots,Y_R$ independently from
$\mu_Q$. At each $z\in Q$ color $z$ by the tournament in which for
$a<b$ we put $a\to b$ if $S_{\downset z}(Y_a,Y_b)\ge1/2$, and $b\to a$
otherwise. The selected direction has step value at least $1/2$
by the symmetry of $S_{\downset z}$, even for repeated samples.

Identify a monochromatic product with $\{0,1\}^h$ in increasing
coordinate order. Send $i$ to the indicator vector of its principal
ideal in $P_H$, interpreted in that product. This is an induced order
embedding $\phi$, since inclusion of principal ideals is equivalent
to the order. All coordinatewise minima of pairs of image points
remain in the product. In the common color choose distinct indices
$t_1,\ldots,t_h$ in transitive order. Then
\[
 \prod_{(i,j)\in E} S_{C_{ij}}(Y_{t_i},Y_{t_j})\ge2^{-m}.
\]
The product and the indices may depend on the data. Sum this
nonnegative expression over all choices of product and ordered
distinct indices before taking expectations. There are at most
$N^{2h}R^h$ choices. For each fixed choice its expectation is
$s_\phi$ by conditional independent sampling. Thus some fixed
embedding satisfies
\[
 s_\phi\ge\beta:=2^{-m}N^{-2h}R^{-h}>0.
\]

First fix $H$, then $R,N,Q$ and $\beta$. Choose $\eps>0$ with
$m\eps^{1/4}<\beta/4$, which fixes $L$. Next choose $b,M$ so large
that the right side of~\eqref{eq:count} plus $m/\sqrt M$ is less
than $\beta$. Finally require~\eqref{eq:host} of the host $T$.
For every such $T$, Lemma~\ref{lem:count} gives positive probability
of a labeled copy of $H$. The cases $h\le1$ are immediate.
\end{proof}

\section{Consequences for domination and backedge graphs}
\label{sec:consequences}

Poset tournaments are closed under reversal, by reversing a witnessing
order along with the arcs. They are also closed under substitution.
Concatenate the witnessing orders of the fibers in a witnessing order
of the base. For an increasing path of two forward arcs the required
shortcut follows from the fiber order if all three vertices lie in
one fiber, from uniform orientation if they occupy two fibers, and
from the base order if they occupy three.

Domination itself can increase upon vertex deletion, for example
when the source of $1\Rightarrow C_3$ is deleted.

\begin{corollary}\label{cor:dom}
The following statements hold, in the numbering of~\cite{NSS}.
\begin{enumerate}[leftmargin=3.7em]
\item[\textup{8.7.}] If $H_1,H_2,H_3$ are rebels, so is
$\Delta(H_1,H_2,H_3)$.
\item[\textup{9.1.}] For every $c\ge1$ there are $K,k$ such that
$\dom(T)\ge K$ forces a subtournament of order at most $k$ and
domination number at least $c$.
\item[\textup{9.2.}] Each $S_t$ is a rebel.
\item[\textup{9.4.}] For every $c\ge0$, sufficiently large $\dom(T)$
forces a subtournament whose reverse has domination number at least $c$.
\item[\textup{9.5.}] For every $c\ge0$, sufficiently large $\sd(T)$
forces a vertex $v$ with $\sd(T[N_T^+(v)])\ge c$.
\item[\textup{9.6.}] The reverse of every rebel is a rebel.
\end{enumerate}
\end{corollary}
\begin{proof}
A cyclic triangle can be ordered with just one forward arc. Thus
Theorem~\ref{thm:rebel} and substitution give 8.7 and inductively 9.2.
Reversal gives 9.6. For 9.1 take $k=|V(P(c))|$ and choose $K$ to
force $P(c)$ by Theorem~\ref{thm:rebel}. For 9.4 force $P(c)^{\rev}$
instead. For 9.5, the tournament $1\Rightarrow P(c)$ is a poset
tournament by substitution into a transitive pair. Force it inside a
subtournament witnessing $\sd(T)$. The out-neighborhood of the added
vertex contains $P(c)$, as required. In the last two constructions
one may replace $c=0$ by $c=1$.
\end{proof}

\subsection{Which graphs are unavoidable in every order?}

Call a graph $F$ \emph{unavoidable} if some $K$ guarantees that whenever
$\dom(T)\ge K$, the backedge graph of every ordering of $T$ contains
an induced $F$. A comparability graph admits an orientation in which
each directed two-edge path has its oriented shortcut. A permutation
graph is the graph of disagreements of two linear orders.

\begin{theorem}\label{thm:permutation}
The unavoidable graphs are precisely the permutation graphs. For a
permutation graph of order $h\ge1$, the threshold $h^2$ suffices.
In particular Conjecture~7.3 of~\cite{NSS} is false.
\end{theorem}
\begin{proof}
The necessity combines two observations in Section~7 of~\cite{NSS}.
The layer order of $P(d)$ has a comparability graph as its backedge
graph by inclusion. Reversing the order alone complements this graph.
As $d$ is arbitrary, an unavoidable graph $F$ and its complement
must both be comparability graphs.

Take transitive orientations of $F$ and its complement. Their union
is a transitive tournament, since in a directed triangle two consecutive
arcs would belong to the same orientation and force a shortcut. Reverse
only the orientation of $F$. The same argument gives a second transitive
tournament. The two transitive orders disagree exactly on $E(F)$.

For sufficiency we give the interval argument underlying
\cite[Theorem~7.4]{NSS}. In a tournament with a specified order and
$\dom(T)\ge h^2$, define the external domination number of $I$ as the
least size of a set anywhere in $T$ whose closed out-neighborhoods
cover $I$. This function is subadditive, monotone, and increases by
at most one on adding a vertex. Choose successively $h$ disjoint
intervals of external domination number $h$, each a shortest prefix
of the remaining suffix reaching $h$. After $j$ choices the remaining
suffix has value at least $h^2-jh$, so the choices are possible.

Assign the intervals to the vertices of $F$ in its first representing
order. Select one representative per interval, processing vertices in
reverse of the second order. The fewer than $h$ already chosen vertices
cannot dominate the next interval. A vertex in it therefore beats all
of them. The induced tournament follows the second order and the host
order follows the first, giving exactly $F$ as the induced backedge graph.

Finally $C_6$ is a comparability graph by orienting from one bipartition
class to the other. Its complement is two triangles joined by a perfect
matching. In a transitive orientation the middle vertex of one triangle
has both an incoming and an outgoing triangle edge. Its matching edge
in either direction creates a two-edge path without a shortcut. Thus
the complement is not a comparability graph, disproving the proposed
characterization.
\end{proof}

\section{Coloring out-neighborhoods}
\label{sec:H}

Here we study $N_T^+(v)$, which is independent of the vertex order.
This differs from the backedge neighborhood used in defining $\lchi$.

\subsection{A dichotomy for forbidden subtournaments}

We use the fact that $\chH$ is monotone and subadditive on vertex
sets. Both properties follow by restricting color classes and using
separate palettes for disjoint sets.

\begin{theorem}\label{thm:H}
For a nontransitive tournament $H$ the following are equivalent.
\begin{enumerate}[label=\textup{(\roman*)}]
\item For every integer $c\ge0$ there is $d$ such that $\chH(T)\ge d$
forces some $v$ with $\chH(T[N_T^+(v)])\ge c$.
\item $H$ is a poset tournament.
\end{enumerate}
If $H$ is not a poset tournament, then for every prime $p\ge |V(H)|$
and every positive integer $q$ there is a tournament $T$ with
\[
 \chH(T)>q,\qquad \max_v\chH(T[N_T^+(v)])\le3p-1 .
\]
\end{theorem}

\begin{proof}[Proof of the positive direction]
Suppose $H$ is a poset tournament of order $a$. Let $\Pow{H}{1}=H$ and
$\Pow{H}{r}=H[\Pow{H}{r-1}]$. These powers are poset tournaments.
An $H$-free set meets at most $a-1$ top-level blocks, since one
representative from each block induces $H$. By induction such a set
has at most $(a-1)^r$ vertices, and hence
\[
 \chH(\Pow{H}{r})\ge (a/(a-1))^r.
\]
For $c\ge1$ choose $r$ so this bound is at least $c$. The poset
tournament $1\Rightarrow\Pow{H}{r}$ is forced at some domination
threshold $K$ by Theorem~\ref{thm:rebel}. Its first vertex has the
required out-neighborhood. Thus if no such vertex exists, the host
has a dominating set of at most $K-1$ vertices. Their closed
out-neighborhoods cover the host, each costing at most $c$ colors,
including one for the center. This gives $\chH(T)\le c(K-1)$, so
$d=c(K-1)+1$ suffices. For $c=0$ use $d=1$.
\end{proof}

There exist non-poset tournaments, so the negative direction will
disprove Conjecture~2.10 of~\cite{NSS}. To see existence take three
groups of $s$ vertices each indexed by $\mathbb Z/s\mathbb Z$. The
$s^2$ triples indexed $(i,j,i+j)$ in the three groups are pairwise
edge-disjoint. For any fixed order, the forward transitivity condition
fails on each triple with probability $1/8$ in a uniform random
tournament, independently. The probability that any order works is
at most $(3s)!(7/8)^{s^2}<1$ for large $s$.

\subsection{A covering lemma for the negative direction}

We will use the following consequence of Dold's theorem to force a
monochromatic edge in a hypergraph of partial functions.

\begin{lemma}\label{lem:cover}
Let $p$ be prime and let the cyclic group of order $p$ act freely by
orthogonal transformations on $S^n$, with generator $\tau$. If $q\ge1$
and $n\ge (q-1)(p-1)$, then every open cover $U_1,\ldots,U_q$ of $S^n$ has
a member containing a whole orbit.
\end{lemma}
\begin{proof}
The case $q=1$ is immediate, so assume $q\ge2$.
Choose continuous nonnegative functions $f_c$ summing to one with
$\{f_c>0\}\subseteq U_c$. For instance, normalize the distances to the
complements, taking the constant one for an empty complement. Set
\[
 A_{cj}(x)=f_c(\tau^j x)-\frac1p\sum_{a=0}^{p-1} f_c(\tau^a x)
 \quad(1\le c\le q,\ 0\le j<p).
\]
At a zero of $A$ a positive coordinate of the common vector of weights
puts the entire orbit into the corresponding open set. If there is no
zero, normalizing $A$ gives an equivariant map from $S^n$ to the unit
sphere of the space of matrices with all row and column sums zero. The column
sums vanish because the weights sum to one at each point of the orbit.
This space has $(q-1)(p-1)$ free entries, since its last row and column
are determined by the other entries. Its unit sphere has dimension
$(q-1)(p-1)-1$, and the action shifts each row cyclically. Since $p$ is
prime, a nonidentity shift fixes only constant rows and thus acts freely
on that sphere.

For a nontrivial finite group $G$, Dold's theorem~\cite{Dold} forbids
a $G$-equivariant map from an $r$-connected free $G$-complex to a
free $G$-complex of dimension at most $r$. Here $r=n-1$. Both actions
admit equivariant triangulations, for example by taking the boundary
of the convex hull of the orbits of a basis and its negatives, then
subdividing barycentrically and projecting radially. This proves the
lemma.
\end{proof}

\subsection{Partial functions on predecessor sets}

Fix a non-poset tournament $H$, a prime $p\ge |V(H)|$, and $q\ge1$.
Take $d=q(p-1)+1$ and $P=P(2d)$ from Section~\ref{sec:rebels}.
Thus $\dom(P)>2d$. Put $I_i=N^-_P(i)$, which is nonempty for every
$i$. Define a $p$-uniform hypergraph $\cH$ on
\[
 V(\cH)=\{(i,\sigma):i\in V(P),\ \sigma:I_i\to\mathbb Z/p\mathbb Z\}.
\]
A set of $p$ distinct vertices forms an edge if the functions of each
pair disagree at every coordinate common to their domains. The condition
is vacuous on an empty intersection. A proper hypergraph coloring
has no monochromatic edge.

\begin{lemma}\label{lem:function}
The hypergraph $\cH$ has chromatic number greater than $q$.
\end{lemma}
\begin{proof}
Let $\zeta$ be a primitive $p$th root of unity and act on the unit
sphere $S^{2d-1}\subset\mathbb C^d$ by $x\mapsto\zeta x$.
For each $j\in V(P)$ choose a complex linear form $L_j$.
A coordinate $j$ is good at $x$ if there is a unique maximizing
residue $a$ for
\[
 \Rea(\zeta^{-a} L_j(x)).
\]
Its label is then $a$. Multiplying $x$ by $\zeta$ preserves goodness
and increases each good label by one.

The forms may be chosen with at most $2d-1$ bad coordinates at every
sphere point. Indeed a bad coordinate satisfies one of the finitely
many real linear equations
\[
 \Rea((\zeta^{-a}-\zeta^{-b})L_j(x))=0,\qquad a\ne b .
\]
For any $2d$ distinct coordinates and one such equation at each, the
determinant of the real coefficient matrix is a nonzero polynomial
in the form coefficients. Each real functional can be prescribed
arbitrarily since its complex multiplier is nonzero, and the forms
at distinct indices can be chosen independently. Avoiding the finitely
many determinant zero sets gives the assertion.

Associate with $(i,\sigma)$ the open set on which all coordinates in
$I_i$ are good with the prescribed labels. The sets cover the sphere.
Indeed the bad coordinates do not dominate $P$, so some $i$ outside
them beats them all. Then $I_i$ avoids every bad coordinate.

Given a proper $q$-coloring, take the union of these open sets in each
color. Since $2d-1\ge(q-1)(p-1)$, Lemma~\ref{lem:cover} gives a whole
orbit in one union. At each orbit point choose a witnessing vertex of
that color. Two choices with the same index are distinct because their
common domain is nonempty and the labels differ. Choices with different
indices are distinct already. The label shifts ensure disagreement on
every common coordinate. This is a monochromatic edge, a contradiction.
\end{proof}

\subsection{Making the hypergraph sparse}

\begin{lemma}\label{lem:lift}
There is a finite $p$-uniform hypergraph $\cH'$ of chromatic number
greater than $q$ with a map to $V(\cH)$ taking each edge bijectively
onto an edge of $\cH$. Distinct edges of $\cH'$ meet in at most one
vertex. No three distinct edges have three distinct vertices witnessing
their three pairwise intersections.
\end{lemma}
\begin{proof}
Replace each base vertex by $M$ copies. Over each base edge, independently
include each choice of one copy of each vertex with probability
$\rho=M^{5/4-p}$. Keep $\cH,p,q$ fixed while $M$ grows. For fixed subsets
of size at least $M/(2q)$ in each of the $p$ groups over a given edge,
the probability that their product contains no chosen edge is at most
\[
 \exp(-\rho(M/(2q))^p)=\exp(-M^{5/4}/(2q)^p).
\]
A union bound over at most $|E(\cH)|2^{pM}$ choices shows that with
probability tending to one every such product contains an edge.

Two distinct edges meeting in at least two vertices use at most $2p-2$
vertices. A triple with three distinct intersection witnesses uses at
most $3p-3$. There are only a bounded number of base choices and
identification patterns. Thus the expected numbers of bad pairs and
triples are respectively
\[
 O_{\cH}(M^{2p-2}\rho^2)=O_{\cH}(M^{1/2}),\qquad
 O_{\cH}(M^{3p-3}\rho^3)=O_{\cH}(M^{3/4}).
\]
By Markov's inequality some outcome has the product property and
fewer than $M/2$ bad configurations. Choose one vertex from each
bad configuration, delete their union, and take the induced hypergraph.
More than half of each group survives, and the product property still
holds on surviving subsets at the original threshold. Projection gives
the desired map.

A proper $q$-coloring would assign to each base vertex a most frequent
color among its surviving copies, appearing at least $M/(2q)$ times.
By Lemma~\ref{lem:function} some base edge would be monochromatic in
this assignment. The product property then gives a surviving monochromatic
edge, a contradiction.
\end{proof}

\begin{proof}[Completion of the proof of Theorem~\ref{thm:H}]
Let $J$ be the graph joining vertices of $\cH'$ that share a hyperedge.
A vertex projecting to $(i,\sigma)$ has index $i$ and word $\sigma$.
Substitute at each $i$ in $P$ a transitive tournament on all vertices
of index $i$, obtaining a poset tournament $T_0$. On each hyperedge
replace its orientations by a fixed $p$-vertex tournament containing
$H$. This defines a tournament $T$, since Lemma~\ref{lem:lift} ensures
that no pair is prescribed twice.

Every hyperedge contains $H$, so $\chH(T)>q$. Conversely every
independent set of $J$ induces an $H$-free tournament, since its
orientations are unchanged from the poset tournament $T_0$ and $H$
is not a poset tournament.

Fix $v$ of index $i$. We cover its out-neighbors in $T$ by independent
sets of $J$ in three steps.
\begin{enumerate}
\item The graph on $N_J(v)$ is a disjoint union of cliques of order
$p-1$. Edges of $\cH'$ through $v$ meet only in $v$, and a further
edge connecting two of their other vertices from different cliques
would give three distinct intersection witnesses. Thus out-neighbors
adjacent to $v$ in $J$ cost at most $p-1$ colors.
\item For an out-neighbor outside $N_J(v)$ of index $j\ne i$, the
arc from $v$ is unchanged, so $i\to j$ in $P$. Its word is defined
at $i$. Partition by that value into at most $p$ independent sets,
since adjacent words disagree on shared coordinates.
\item For the remaining out-neighbors of index $i$, fix any coordinate
in $I_i$ and partition by its value, using at most $p$ further
independent sets.
\end{enumerate}
This gives $\chH(T[N_T^+(v)])\le(p-1)+p+p=3p-1$. As $p$ is fixed
while $q$ is arbitrary, condition~\textup{(i)} fails for $c=3p$.
\end{proof}

\section{Local partitions and the threshold at \texorpdfstring{$S_4$}{S4}}
\label{sec:counterexample}

We return to the local chromatic number defined by the backedge
neighborhoods of one order. There is a useful link to domination.
The first vertex in an order attaining $\lchi(T)$ beats all but its
in-neighbors, which can be covered by $\lchi(T)$ transitive sets.
Taking their first vertices in transitive order and the original first
vertex gives $\dom(T)\le\lchi(T)+1$ as in~\cite[Theorem~12.1]{NSS}.
Consequently a partition into at most $K$ parts of local chromatic
number at most $k$ gives $\dom(T)\le K(k+1)$. A bound on domination alone does not give the desired
partition. Each $S_t$ is a rebel by Corollary~\ref{cor:dom}, yet
excluding $S_t$ does not always force such a partition.

\begin{conjecture}[Nguyen, Scott, and Seymour {\cite[Conjecture~13.2]{NSS}}]
\label{conj:partition}
For every $t\ge1$ there are integers $K\ge1$ and $k\ge0$ such that
every $S_t$-free tournament admits a partition into at most $K$ parts
of local chromatic number at most $k$.
\end{conjecture}

For $t=1$ the only $S_t$-free tournament is empty, and for $t=2$ every
such tournament is transitive. For $t=3$, one part suffices by
\cite[Theorem~12.2]{NSS}. For $t\ge5$, Nguyen, Scott, and Seymour gave
examples showing that one part need not suffice
\cite[Section~13]{NSS}. The following construction handles every fixed
number of parts, starting at $t=4$.

\begin{theorem}
\label{thm:counterexample}
Let $K\ge1$ and $k\ge0$ be integers. If $R,G$ are nonempty $S_3$-free
tournaments with $\tchi(R)>K$ and $\tchi(G)>Kk$, then $R[G]$ is
$S_4$-free and every partition of $V(R[G])$ into at most $K$ parts has
a part of local chromatic number greater than $k$.
\end{theorem}

The two factors may be equal. Theorem~\ref{thm:layers} gives such
$S_3$-free tournaments of arbitrarily large chromatic number.
Since $S_4\ind S_t$ for all $t\ge4$, Theorem~\ref{thm:counterexample}
disproves Conjecture~\ref{conj:partition} for every such $t$.
The proof turns on a single observation. In a part of local chromatic
number at most $k$, the indices of the fibers contributing more than
$k$ colors must form a transitive set.

We give a second source of the two factors. It has the advantage that
the disproof of Conjecture~\ref{conj:partition} can be checked in Lean
independently of the random construction in Section~\ref{sec:layers}.

\begin{lemma}\label{lem:shift}
For every integer $d\ge0$ there is a finite $S_3$-free tournament
of chromatic number greater than $d$.
\end{lemma}
\begin{proof}
For $\ell,n\ge1$ let the vertices of the shift graph $G_\ell(n)$
be the strictly increasing $\ell$-tuples in $[n]$. Join the first
and last $\ell$ entries of each increasing $(\ell+1)$-tuple, viewed
as two vertices. Call the move from the first tuple to the last a
\emph{shift}.

For fixed $\ell$ the chromatic numbers of $G_\ell(n)$ are unbounded.
Indeed, $G_1(n)$ is complete. Given a $q$-coloring of $G_{\ell+1}(n)$,
assign to each $\ell$-tuple the set of colors of its one-term
extensions on the right. If $x$ shifts to $y$, the tuple formed by
prepending the first entry of $x$ to $y$ is an extension of $x$.
Its color is absent from the set assigned to $y$, since it shifts
to every extension of $y$. Thus $G_\ell(n)$ is $2^q$-colorable,
which proves the claim by induction.

Choose $n$ with $\chi(G_8(n))>2d$. Every set of at most seven vertices
of $G_8(n)$ induces a bipartite graph. To see this, mark the first
entries of the chosen tuples. Each tuple has eight distinct entries,
so at least one is unmarked. In a shift between two chosen tuples
the position of the first unmarked entry decreases by one, since
the discarded entry is marked. The parity of this position gives
a proper two-coloring.

Order $G_8(n)$ lexicographically and form its tournament $T$.
The graph is triangle-free, so Lemma~\ref{lem:back} gives
$\tchi(T)>d$. The same lemma shows that every subtournament on
at most seven vertices is two-colorable. Since $S_3$ has seven
vertices and chromatic number three, $T$ is $S_3$-free.
\end{proof}

\subsection{Substitution and cyclic triangles}

Two features of substitution drive the construction. The first controls
the largest $S_s$ that can occur in a product. The second forces a
large backedge neighborhood whenever three highly chromatic fibers
form a cyclic triangle.

\begin{proposition}
\label{prop:avoidance-product}
Let $a,b\ge2$. If $R$ is $S_a$-free and each $T_i$ is
$S_b$-free, then $R[T_1,\ldots,T_m]$ is $S_{a+b-2}$-free.
Moreover, if $s(T)=\max\{u:S_u\ind T\}$ for nonempty $T$, then
\[
 s(R[G])=s(R)+s(G)-1
\]
for all nonempty $R,G$.
\end{proposition}

\begin{proof}
Every proper module of $\Delta(A,B,C)$, with all three parts
nonempty, lies in one part. If a module meets exactly two parts, a
vertex in the third distinguishes two of its vertices. If a module
meets all three parts, each vertex outside it distinguishes two of its
vertices.

We claim that if $S_u$, $u\ge b$, is partitioned into $S_b$-free
modules, its quotient contains $S_{u-b+2}$. Every module is proper
and hence lies in one of the three defining parts. For $u=b$, the
quotient contains a cyclic triangle. For $u>b$, induction gives
$S_{u-b+1}$ in each of the two large quotient parts. Those copies
and the singleton form $S_{u-b+2}$.

If $S_{a+b-2}$ occurred in the substitution, its nonempty
intersections with the fibers would give such a partition. Its quotient
would contain $S_a$ and would be an induced subtournament of $R$,
a contradiction.

For the equality, set $u=s(R)$ and $v=s(G)$. The first assertion
gives $s(R[G])\le u+v-1$. Conversely, $R[G]$ contains $S_u[S_v]$.
This product contains $S_{u+v-1}$, by induction on $u$. For
$u=1$ the assertion is immediate. At the next step, take copies in
the two large parts and one vertex of the remaining fiber.
\end{proof}

\begin{lemma}
\label{lem:heavy-triangle}
For nonempty $A,B,C$,
\[
 \lchi(\Delta(A,B,C))\ge\min\{\tchi(A),\tchi(B),\tchi(C)\}.
\]
\end{lemma}

\begin{proof}
Fix an order and rotate the names of the parts so that its last vertex
lies in $A$, where $A\Rightarrow B\Rightarrow C\Rightarrow A$.
Its backedge neighborhood contains all of $B$.
\end{proof}

\begin{proof}[Proof of Theorem~\ref{thm:counterexample}]
Proposition~\ref{prop:avoidance-product} shows that $R[G]$ is
$S_4$-free. Consider a partition $X_1,\ldots,X_m$, with $m\le K$,
and denote the fiber at $x\in V(R)$ by $G_x$.
For each $x$, some index $i(x)$ satisfies
$\tchi(X_{i(x)}\cap V(G_x))>k$. Otherwise, separate palettes for
the $m$ intersections would color $G_x$ with at most $Kk$ colors.
Since $\tchi(R)>K$, some set of indices with a common label contains
a cyclic triangle. The three corresponding intersections all lie in
one part of the partition. By Lemma~\ref{lem:heavy-triangle} and
monotonicity, that part has local chromatic number greater than $k$.
\end{proof}

\section{Chromatic extraction and partitions}
\label{sec:extraction}

For a nonempty tournament $T$ and an integer $k\ge0$, define the
\emph{extraction number} by
\[
 \tchi_k(T)=\max\{\tchi(T[U]):U\subseteq V(T),\ \lchi(T[U])\le k\},
\]
and let $p_k(T)$ be the minimum number of parts of local chromatic
number at most $k$ in a partition of $V(T)$. Coloring the parts with
disjoint palettes gives $\tchi(T)\le p_k(T)\tchi_k(T)$.
The two parameters behave differently even for $S_4$-free tournaments.
Theorem~\ref{thm:extremal-partition} gives a single example at each
chromatic number $h$ where one part can retain all $h$ colors and
yet the partition may require order $h/k$ parts. Repeated
substitution at a common scale limits the chromatic number retained
by any one part. We determine both quantities in this family and
the worst possible extraction number at a prescribed substitution depth.

\subsection{Estimates for a substitution}

We first record two substitution estimates. A transitive coloring of a
base with $r$ colors and colorings of its fibers with at most $g$
colors always give an $rg$-coloring of the substitution. Indeed, the
fibers over each transitive set can share a palette.

\begin{lemma}
\label{lem:extraction-substitution}
If $T=R[T_1,\ldots,T_m]$, $r=\tchi(R)$, and
$M=\max_i\tchi_k(T_i)$, then for every integer $k\ge0$,
\[
 \tchi_k(T)\le M+(r-1)\min\{k,M\}.
\]
\end{lemma}

\begin{proof}
Take $U\subseteq V(T)$ with $\lchi(T[U])\le k$, and let
$U_i=U\cap V(T_i)$. Each $U_i$ has chromatic number at most $M$.
For $M\le k$, the product coloring gives $\tchi(U)\le rM$.
Suppose $M>k$. By Lemma~\ref{lem:heavy-triangle}, the indices with
$\tchi(U_i)>k$ induce a transitive subtournament of $R$. From
an optimal coloring of each $U_i$, put its first $k$ color classes
(or all of them, if fewer) into a first group. These groups together
use at most $rk$ colors. The remaining vertices occur only over the
transitive set of indices, so their fibers can share $M-k$ further
colors.
\end{proof}

\begin{lemma}
\label{lem:local-one-product}
If $T=R[T_1,\ldots,T_m]$, then
\[
 \lchi(T)\le\lchi(R)\max_i\tchi(T_i)+\max_i\lchi(T_i).
\]
For nonempty $R,G$,
\[
 \tchi(R[G])\ge \frac{|V(R)|}{\atr(R)}\,\tchi(G).
\]
\end{lemma}

\begin{proof}
Choose orders attaining the local bounds in the base and in each
fiber, and list the fibers consecutively in base order. For a vertex in
fiber $i$, the external fibers in its backedge neighborhood are
indexed by the backedge neighbors of $i$. Their product coloring
uses at most $\lchi(R)\max_j\tchi(T_j)$ colors. Its internal
neighbors need at most $\lchi(T_i)$ further colors.

In any coloring of $R[G]$, each fiber needs at least $\tchi(G)$
colors. Each color meets at most $\atr(R)$ fibers, since their
indices form a transitive set. Counting incidences proves the bound.
\end{proof}

\subsection{A lower bound for bounded substitution depth}

Let $\mathcal B$ be a nonempty class of nonempty tournaments closed
under nonempty induced subtournaments. Define $\mathcal B^{(1)}=\mathcal B$
and, recursively,
\[
 \mathcal B^{(d)}=
 \{R[T_1,\ldots,T_m]:R\in\mathcal B,\ T_i\in\mathcal B^{(d-1)}
                 \text{ for every }i\}.
\]
These classes are nested because $1\in\mathcal B$. They are hereditary
on nonempty tournaments, by restricting each fiber and retaining its
index exactly when the restriction is nonempty.

\begin{lemma}
\label{lem:generic-depth-extraction}
Suppose $\lchi(R)\le k_0$ for every $R\in\mathcal B$, where $k_0$
is a nonnegative integer. Let $d\ge1$ and $k\ge k_0$ be integers
and $T\in\mathcal B^{(d)}$.
Set $h=\tchi(T)$, $c=\tchi_k(T)$, and
$s=\lfloor(k+1)/(k_0+1)\rfloor$. Then
\[
 h\le c\left\lceil c/s\right\rceil^{d-1}.
\]
In particular, $\tchi_{k_0}(T)\ge h^{1/d}$.
\end{lemma}

\begin{proof}
In a substitution with base $R\in\mathcal B$ and fibers of chromatic
number at most $s$, the local chromatic number is at most
$(k_0+1)s-1\le k$, by Lemmas~\ref{lem:basic}
and~\ref{lem:local-one-product}. This holds after omitting any fibers
as well, since $\mathcal B$ is hereditary.

We prove the stated bound by induction on $d$. For $d=1$, $c=h$.
For $d\ge2$, write $T=R[T_1,\ldots,T_m]$, let
$M=\max_i\tchi(T_i)$, and put $b=\lceil c/s\rceil$. Every fiber
has extraction number at most $c$, so induction gives
$M\le c b^{d-2}$. In a coloring of each fiber, group the classes
in batches of at most $s$ and combine batches of the same index
across fibers. The preceding observation shows that each combined batch
has local chromatic number at most $k$, hence chromatic number at most
$c$. There are at most
$\lceil M/s\rceil\le b^{d-1}$ batches. Coloring them separately
gives the required inequality. At $k=k_0$, we have $s=1$.
\end{proof}

Let $\mathcal C_1$ consist of the nonempty $S_3$-free tournaments,
put $\mathcal C_d=\mathcal C_1^{(d)}$, and fix an absolute integer
$k_*\ge1$ bounding $\lchi$ on $\mathcal C_1$
\cite[Theorem~12.2]{NSS}. Iterating Proposition~\ref{prop:avoidance-product}
shows that each $T\in\mathcal C_d$ is $S_{d+2}$-free, and
Lemma~\ref{lem:generic-depth-extraction} gives
$\tchi_{k_*}(T)\ge\tchi(T)^{1/d}$.

\subsection{The maximum partition requirement}

For every tournament with chromatic number $h$, grouping an optimal
coloring into batches of at most $k+1$ colors gives
$p_k(T)\le\lceil h/(k+1)\rceil$, by Lemma~\ref{lem:basic}.
Already among $S_4$-free tournaments this upper bound has the correct
order for every $h,k$. The same examples have an induced subtournament
of full chromatic number and local chromatic number at most one.

\begin{theorem}
\label{thm:extremal-partition}
For every integer $h\ge1$, there exists a strongly connected $S_4$-free tournament
$T_h\in\mathcal C_2$ with $\tchi(T_h)=h$ such that, simultaneously
for every integer $k\ge1$,
\[
 \tchi_k(T_h)=h,\qquad
 \max\!\left\{1,\frac{h}{18k}\right\}
 \le p_k(T_h)\le\left\lceil\frac{h}{k+1}\right\rceil.
\]
\end{theorem}

\begin{proof}
Fix an integer $n\ge1$. Let $F$ be the Kneser graph on the
$4n$-subsets of a $9n$-element set, with disjoint sets adjacent.
Lov\'asz's theorem gives $\chi(F)=n+2$ \cite{Lovasz}. This graph has
no odd cycle of length at most seven. Indeed, if $A,B,C$ occur
consecutively on a walk, then $A,C$ lie in the $5n$-element
complement of $B$, so $|A\setminus C|\le n$. After $2i$ steps
at most $in$ elements of the starting set have been lost. For
$i\le3$ the last set still meets the first, so one more edge cannot
close the walk.

Choose an order of $F$ and form a tournament $R$ with $F$ as its
backedge graph. Gir\~ao et al.\ used the analogous construction on
Schrijver graphs \cite[proof of Corollary~3]{Girao}.
Each neighborhood in $F$ is independent, giving
$\lchi(R)\le1$. Every subgraph of $F$ on seven vertices is
bipartite, so $R$ is $S_3$-free. By
Lemma~\ref{lem:back}, each transitive color class of $R$
splits into at most two independent sets of $F$. Hence, with
$r=\tchi(R)$,
\[
 (n+2)/2\le r\le n+2\le4n.
\]
Put $Q=R[R]$, which is $S_4$-free by
Proposition~\ref{prop:avoidance-product}. Inside the fiber indexed by
the $4n$-set $A$, color the $r$ transitive classes with distinct
elements of $A$. The fiber indices using any fixed element form an
independent set in $F$ and hence a transitive set in $R$.
This colors $Q$ with at most $9n$ colors.

For every $k\ge1$ we have $p_k(Q)\ge\lceil r/k\rceil$.
Indeed a partition into $p<r/k$ admissible sets would have both
$p<r$ and $pk<r$, contradicting Theorem~\ref{thm:counterexample}.
Thus the squares $Q$ alone have
$p_k(Q)=\Theta(\max\{1,\tchi(Q)/k\})$ and
$\tchi_k(Q)=\Theta(\tchi(Q))$ uniformly in $n,k$, the latter
because one fiber has chromatic number $r$.

To prescribe $h$ exactly, delete vertices of $R(h)$ from
Lemma~\ref{lem:sparse-base} until a subtournament $V$ of chromatic
number $h$ remains. It is $S_3$-free and $\lchi(V)\le1$.
For $h\ge10$, take $n=\lfloor(h-1)/9\rfloor$ and set
$T_h=\Delta(Q,V,1)$. Its base is $\Delta(R,1,1)$, and its
fibers are $R,\ldots,R,V,1$. This base is $S_3$-free. Indeed,
a copy meeting more than one block must meet all three by strong
connectivity. Its five vertices in $R$ would then be a proper
module of $S_3$, whereas every such module has size at most three
by the proof of Proposition~\ref{prop:avoidance-product}.
Thus $T_h\in\mathcal C_2$, and its three cyclic blocks make it strong.
As $\tchi(Q)\le9n<h=\tchi(V)$, Lemma~\ref{lem:cyclic-chromatic}
gives $\tchi(T_h)=h$. The block $V$ witnesses $\tchi_k(T_h)=h$
for every $k\ge1$. Restriction of a partition to $Q$ gives
\[
 p_k(T_h)\ge p_k(Q)\ge\frac{n+2}{2k}\ge\frac{h}{18k}.
\]
For $2\le h\le9$, use $T_h=\Delta(1,V,1)$, a strong member of
$\mathcal C_2$ with chromatic number $h$. The lower bound on
$p_k$ is then just one. For $h=1$, use the singleton.
The universal batch bound gives the upper bound throughout.
\end{proof}

\subsection{Repeated substitution at one scale}

Write $\Pow{R}{1}=R$ and $\Pow{R}{d}=R[\Pow{R}{d-1}]$ for $d\ge2$.
Let $R_j=R(j)$, $r_j=\tchi(R_j)$, and $T_{j,d}=\Pow{R_j}{d}$.
Here $r_j\to\infty$, and $T_{j,d}\in\mathcal C_d$ is $S_{d+2}$-free.
For $r_j>1$ it contains $S_{d+1}$ by the product identity in
Proposition~\ref{prop:avoidance-product}, since $s(R_j)=2$.

\begin{theorem}
\label{thm:uniform-tradeoff}
Fix $d\ge1$ and put $h=\tchi(T_{j,d})$. Uniformly in $j$ and in
every integer $k\ge1$,
\[
 \tchi_k(T_{j,d})=\Theta_d\!\left(\min\{h,kh^{1/d}\}\right),\qquad
 p_k(T_{j,d})=\Theta_d\!\left(\max\{1,h^{1-1/d}/k\}\right).
\]
\end{theorem}

\begin{proof}
For $d=1$, $R_j$ itself meets the local bound, so the two
quantities are $h$ and $1$. For $d\ge2$, write
\[
 R=R_j,\quad r=\tchi(R),\quad G=T_{j,d-1},\quad
 g=\tchi(G),\quad T=R[G],\quad q=|V(R)|/\atr(R).
\]
We have $q\ge r/C$ by Lemma~\ref{lem:sparse-base}. The product
coloring and Lemma~\ref{lem:local-one-product} give $qg\le h\le rg$.
Iterating over the levels yields $r q^{d-1}\le h\le r^d$, so
$h^{1/d}\le r\le Ch^{1/d}$. Starting with $\tchi_k(R)=r$ and
iterating Lemma~\ref{lem:extraction-substitution} gives
$\tchi_k(T)\le r+(d-1)k(r-1)\le dkr$. Together with
$\tchi_k(T)\le h$, this proves the extraction upper bound.

Put $a=\lceil k/2\rceil$. For any nonempty induced $G'\subseteq G$
with $\tchi(G')=b\le a$, Lemmas~\ref{lem:basic}
and~\ref{lem:local-one-product} give
$\lchi(R[G'])\le b+(b-1)\le2a-1\le k$.
Deleting vertices one at a time changes chromatic number by at most one,
so we may choose $b=\min\{g,a\}$. Thus
\[
 \tchi_k(T)\ge q\min\{g,a\}
 \ge\frac{1}{2C}\min\{h,kh^{1/d}\}.
\]

In any admissible partition, disjoint palettes for the parts give
$h\le p_k(T)\tchi_k(T)$, which yields the lower bound on $p_k(T)$.
For the upper bound, group the color classes in an optimal coloring of
$G$ into batches of at most $a$. Use identical batches in each fiber.
Each combined batch has the form $R[G']$ just considered. Hence
\[
 p_k(T)\le\lceil g/a\rceil
 \le1+2g/k\le1+2C h^{1-1/d}/k,
\]
where $g\le h/q\le Ch/r$.
\end{proof}

The endpoint $k=0$ has a different formula for every nonempty
tournament $T$. Local chromatic number zero is equivalent to
transitivity, so $\tchi_0(T)=1$ and $p_0(T)=\tchi(T)$.

For fixed $k\ge1$ and $t\ge3$, taking $d=t-2$ gives $S_t$-free
examples with $h\to\infty$ and $\tchi_k=O_{t,k}(h^{1/(t-2)})$.
Thus a power-law lower bound valid for all $S_t$-free tournaments at
fixed $k$ has exponent at most $1/(t-2)$. For $k=0$ the exponent
is at most zero.

\subsection{The worst case over the depth class}

Theorem~\ref{thm:uniform-tradeoff} uses the same base at every level.
Allowing the final level to have a different chromatic scale determines
the least extraction number over the entire class for prescribed $h,k$.

\begin{theorem}
\label{thm:depth-minimax}
For every $d\ge1$, uniformly in the integers $h\ge1$ and
$k\ge k_*$,
\[
 \min_{\substack{T\in\mathcal C_d\\\tchi(T)=h}}\tchi_k(T)
 =\Theta_d\!\left(\min\{h,k^{1-1/d}h^{1/d}\}\right).
\]
\end{theorem}

\begin{proof}
First take $k\le h$, and put $s=\lfloor(k+1)/(k_*+1)\rfloor$.
For any $T$ in the minimum, vertex deletion gives a subtournament of
chromatic number $s$. Its local chromatic number is at most $s-1\le k$.
Thus $c=\tchi_k(T)\ge s$. Lemma~\ref{lem:generic-depth-extraction} gives
\[
 h\le c\lceil c/s\rceil^{d-1}\le c(2c/s)^{d-1}.
\]
Since $s\ge k/(2(k_*+1))$, this yields the lower bound, with $k_*$
an absolute constant.

For the matching construction let $u=(h/k)^{1/d}\ge1$.
Set $U_1=R(ku)$ and $U_i=R(u)[U_{i-1}]$ for $2\le i\le d$.
Lemma~\ref{lem:sparse-base} and the chromatic lower bound under
substitution give
\[
 \tchi(U_d)\ge u^{d-1}\tchi(R(ku))\ge ku^d=h.
\]
At the bottom, $\tchi_k(U_1)\le Cku$. At each further level,
Lemma~\ref{lem:extraction-substitution} increases this upper bound by
at most $k\tchi(R(u))\le Cku$. Therefore
$\tchi_k(U_d)\le dCku=dC k^{1-1/d}h^{1/d}$.
Delete vertices of $U_d$ until the chromatic number is exactly $h$.
The resulting tournament belongs to $\mathcal C_d$ and inherits the
same extraction bound. This also shows that the minimum is attained
over a nonempty family. For $k>h$, take an induced subtournament
of $R(h)$ of chromatic number $h$ to see nonemptiness. Every
tournament of chromatic number $h$ then has local chromatic number
at most $h-1$, so the minimum equals $h$.
\end{proof}

\section{Bounded partitions}
\label{sec:partitions}

Let $\mathcal P$ consist of all nonempty tournaments $H$ for which
some integers $K\ge1$ and $k\ge0$ satisfy $p_k(T)\le K$ for every
nonempty $H$-free tournament $T$. The class $\mathcal P$
is closed under taking nonempty induced subtournaments and reversing
all arcs. Indeed, if $J\ind H$, every $J$-free tournament is $H$-free,
and reversing the arcs preserves the local chromatic number of each part.

\subsection{Directed joins and cyclic substitutions}

\begin{proposition}[Directed joins]
\label{thm:sandwich}
A nonempty tournament belongs to $\mathcal P$ if and only if each
of its strong components belongs to $\mathcal P$.
\end{proposition}

\begin{proof}
It suffices to prove closure under directed joins. Let $A,B\in
\mathcal P$, with respective bounds $(K_A,k_A)$ and $(K_B,k_B)$.
Set $m=\max\{|V(A)|,|V(B)|\}$. By Chudnovsky, Scott, and
Seymour~\cite[Theorem~3.2]{CSS}, the vertices of every
$(A\Rightarrow B)$-free tournament can be partitioned into at most
$2(m+1)^m$ parts, each a singleton or inducing an $A$-free or
$B$-free tournament. Refining these parts gives at most
$2(m+1)^m\max\{K_A,K_B\}$ parts with local chromatic number at
most $\max\{k_A,k_B\}$. Every tournament is the directed join of
its strong components, and each component is induced.
\end{proof}

In particular, $S_3\Rightarrow S_3$ belongs to $\mathcal P$, since
$S_3$-free tournaments have bounded local chromatic number.

By the domination bound in Section~\ref{sec:counterexample}, every
$H\in\mathcal P$ is a rebel. Theorem~\ref{thm:rebel} therefore makes
$H$ a poset tournament. In particular, both $H$ and its reverse are
rebels. We use this fact to obtain another closure property.

The following partition bound uses the ordering and interval
arguments of~\cite[Theorems~3.1 and~3.2]{NSS}.

\begin{lemma}
\label{lem:cyclic-partition-bound}
Let $\mathcal F$ be a hereditary class of tournaments containing
the singleton and closed under directed joins. For $X\subseteq V(T)$,
let $\rho(X)$ be the minimum number of parts in a partition of
$X$ into members of $\mathcal F$, with $\rho(\varnothing)=0$.
Suppose that every induced subtournament $J$ of $T$ satisfies
$\dom(J)\le d_+$ and $\dom(J^{\rev})\le d_-$. If $c\ge1$
is an integer and every arc $y\to x$ of $T$ satisfies
\begin{equation}
\label{eq:cyclic-arc-partition}
 \rho\bigl(N^+(x)\cap N^-(y)\bigr)\le c,
\end{equation}
then
\[
 \rho(V(T))\le 4c(d_++d_-)+2c .
\]
\end{lemma}

\begin{proof}
The function $\rho$ is monotone and subadditive on unions.
If $X\Rightarrow Y$, then
$\rho(X\cup Y)=\max\{\rho(X),\rho(Y)\}$, by reusing the same
part labels on both sides. In particular, adjoining a source or a
sink to a nonempty set preserves $\rho$.

Write $P(a,b)=N^+(a)\cap N^-(b)$. On $V(T)$ form the digraph
$D$ with an arc $a\to b$, for distinct $a,b$, whenever
$\rho(P(a,b))>2c$. By~\eqref{eq:cyclic-arc-partition},
every arc of $D$ is an arc of $T$.

We claim that $D$ is acyclic. Suppose $v_1,\ldots,v_n,v_1$
is a directed cycle of $D$ with distinct $v_1,\ldots,v_n$.
Set $v_{n+1}=v_1$ and write
\[
 P_i=P(v_i,v_{i+1}),\qquad P_i^+=P_i\cap N^+(v_1),\qquad
 P_i^-=P_i\cap N^-(v_1).
\]
At least one of $\rho(P_i^+),\rho(P_i^-)$ exceeds $c$.
Indeed, $v_1$, if present in $P_i$, can be included as a source
or sink on any nonempty side. If both sides are empty, then
$\rho(P_i)\le1$. Since $P_1^-= \varnothing$ and $P_n^-=P_n$,
there is a first $j\ge2$ with $\rho(P_j^-)>c$, and
$\rho(P_{j-1}^+)>c$. The orientations give
\[
 v_1\Rightarrow P_{j-1}^+\Rightarrow v_j
 \Rightarrow P_j^-\Rightarrow v_1 .
\]
If $v_j\to v_1$,~\eqref{eq:cyclic-arc-partition} bounds
$\rho(P_{j-1}^+)$ by $c$. If $v_1\to v_j$, it bounds
$\rho(P_j^-)$ by $c$. Both contradict the choice of $j$.

Take a topological ordering of $D$. For each vertex $v$, let
$A_v$ be its later in-neighbors and $B_v$ its earlier
out-neighbors in $T$. For $x\in A_v$ the arc $x\to v$
cannot belong to $D$, so
\[
 \rho(A_v\cap N^+(x))\le \rho(P(x,v))\le 2c .
\]
Adding $x$ as a source keeps this bound. A dominating set in
$T[A_v]$ therefore covers $A_v$ with at most $d_+$ sets of
value at most $2c$. Similarly, for $x\in B_v$ the arc
$v\to x$ cannot belong to $D$, giving
$\rho(B_v\cap N^-(x))\le 2c$. A dominating set in the reverse
of $T[B_v]$ gives the other bound in
\[
 \rho(A_v)\le 2cd_+,\qquad \rho(B_v)\le 2cd_- .
\]

Put $q=2c(d_++d_-)+c$. Greedily divide the order into
maximal consecutive intervals of value at most $q$, each starting
at the first unused vertex. Suppose that a backedge $y\to x$
crosses a whole intermediate interval $I$, and let $z$ be the
first vertex after $I$. Then $z$ is at or before $y$, and
\[
 I\cup\{z\}\subseteq A_x\cup B_y\cup\bigl(P(x,y)\cup\{y\}\bigr).
\]
Since $y$ is a sink in the last set, that set has value at most
$c$. Hence $\rho(I\cup\{z\})\le q$, contrary to maximality.
Thus intervals of the same parity form a directed join. Their union
has value at most $q$, and together the two parities use at most
$2q$ parts.
\end{proof}

\begin{theorem}[Cyclic extensions]
\label{thm:cyclic-partition}
Let $H=\Delta(L,1,1)$, where $L$ is nonempty.
\begin{enumerate}[label=\textup{(\roman*)},nosep]
\item If $L$ is strongly connected, has more than one vertex, and
is a poset tournament, then every $H$-free
tournament can be partitioned into a bounded number of $L$-free parts.
\item If $L\in\mathcal P$ with local bound $k$, then
$H\in\mathcal P$ with the same local bound.
\end{enumerate}
In both cases there are bounds $d_+,d_-$ on the domination numbers
of $H$-free tournaments and their reverses, respectively. Put
$M=4(d_++d_-)+2$. Then $M$ parts suffice in \textup{(i)}, and
$KM$ suffice in \textup{(ii)} if $K\ge1$ and $p_k\le K$ on the
$L$-free tournaments.
\end{theorem}

\begin{proof}
In either case $L$ is a rebel by Theorem~\ref{thm:rebel} or the
partition bound above. Hence $H$ and $H^{\rev}$ are rebels by
Corollary~\ref{cor:dom}, giving $d_+,d_-$.
In an $H$-free tournament and for every arc $y\to x$,
$N^+(x)\cap N^-(y)$ is $L$-free, since a copy of $L$
there would form $H$ together with $x,y$.
For \textup{(i)}, apply Lemma~\ref{lem:cyclic-partition-bound}
with $c=1$ to the $L$-free tournaments. This hereditary class
contains the singleton, and strong connectivity of $L$ makes it
closed under directed joins. For \textup{(ii)}, use the tournaments
of local chromatic number at most $k$. They have the same closure
properties by Lemma~\ref{lem:basic}, and each $L$-free set needs
at most $K$ such parts. The lemma applies with $c=K$.
\end{proof}

\subsection{Orders in the recursive tournaments}

We next compute the local chromatic number of $S_t$. The construction
also gives bounds for its induced subtournaments and, in turn, exact
partition numbers for $S_t$.

Write $D=\Delta(A,B,1)$, with singleton $z$, and let
$a=\tchi(A)$, $b=\tchi(B)$. Thus $z\Rightarrow A\Rightarrow
B\Rightarrow z$. Split orders of $A$ and $B$ at arbitrary cuts
into consecutive pieces $A_-,A_+$ and $B_-,B_+$. The order
\begin{equation}
\label{eq:cut-order}
 A_-,\ B_-,\ z,\ A_+,\ B_+
\end{equation}
preserves both internal orders. A vertex in $A_-,B_-,A_+,B_+$,
respectively, has external backedge neighbors only in
$\{z\},A_+,B_-,\{z\}$, respectively. Its internal and external
backedge neighbors form a directed join. The backedge neighbors of
$z$ form the join $A_-\Rightarrow B_+$. Consequently the local
chromatic number in this order is at most the maximum of $1$, the
two internal local bounds, and the chromatic numbers of the four pieces.

\begin{lemma}\label{lem:cyclic-lower}
If $\tchi(A)=\tchi(B)=q\ge1$, then
$\lchi(\Delta(A,B,1))\ge\lceil q/2\rceil$.
\end{lemma}

\begin{proof}
In an order of local chromatic number $k$, split $A$ and $B$
according to their position before or after $z$. The backedge
neighbors of $z$ include $A_-$ and $B_+$, so both have
chromatic number at most $k$. If $q\le k$, the claim follows.
Otherwise $A_+$ and
$B_-$ are both nonempty. Every pair between them is a backedge,
so each set also has chromatic number at most $k$. This gives
$q=\tchi(A)\le\tchi(A_-)+\tchi(A_+)\le2k$.
\end{proof}

\begin{theorem}\label{thm:balanced-S}
For every $t\ge1$, $\lchi(S_t)=\lfloor t/2\rfloor$.
More generally, if $T$ is a nonempty induced subtournament of
$S_t$ and $h=\tchi(T)$, then
\[
 \lfloor h/2\rfloor\le\lchi(T)\le\lceil h/2\rceil.
\]
\end{theorem}

\begin{proof}
We prove more for the upper bound. There is a vertex order of local
chromatic number at most $\lceil h/2\rceil$ with a cut whose prefix
and suffix have chromatic numbers at most $\lfloor h/2\rfloor$
and $\lceil h/2\rceil$, respectively. We proceed by induction on
$t$. For $T=1$, take the empty prefix. If $T$ lies in one
large part of $S_t$, use induction there. Otherwise $T$ is a
directed join of two smaller tournaments or has the form
$\Delta(A,B,1)$.

For $T=A\Rightarrow B$, use the two inductive orders and their
cuts, and order $T$ as $A_-,B_-,A_+,B_+$. The only possible
external backedges join $B_-$ to $A_+$ in the backedge graph.
Each affected neighborhood is a directed join of an internal
neighborhood and a subset of one piece. Since $h=\max\{a,b\}$,
its chromatic number is at most $\lceil h/2\rceil$. Cutting
between $B_-$ and $A_+$ gives the required bounds by the
directed-join formula.

For $T=\Delta(A,B,1)$, use~\eqref{eq:cut-order} with the inductive
cuts. The local bound is at most $\lceil m/2\rceil$, where
$m=\max\{a,b\}$. To find a cut, note that adding $z$ to two
pieces $X\subseteq A$ and $Y\subseteq B$ gives chromatic number
\[
 f(x,y)=\max\{x,y\}+\mathbf1_{\{x=y\}},
 \qquad x=\tchi(X),\quad y=\tchi(Y).
\]
This follows from Lemma~\ref{lem:cyclic-chromatic} when both pieces
are nonempty and from the directed-join formula otherwise.
The function $f$ is nondecreasing in each argument.

If $a=b=2s$, both halves in each child need at most $s$ colors.
Put $z$ in the suffix to obtain bounds $s,s+1$, as $h=2s+1$.
If $a=b=2s+1$, put $z$ in the prefix to obtain $s+1,s+1$,
as $h=2s+2$. If $a\ne b$, then $h=m$. For $m=2s$, the
smaller child's prefix needs at most $s-1$ colors. Putting $z$
in the prefix gives $s,s$. For $m=2s+1$, the smaller child's
suffix needs at most $s$ colors. Putting $z$ in the suffix
gives $s,s+1$. This completes the construction.

For the lower bound use the same induction. A directed join inherits
the bound from the child of larger chromatic number. So does a
cyclic substitution when $a\ne b$, since $h=m$. When $a=b$,
Lemma~\ref{lem:cyclic-lower} gives $\lchi(T)\ge\lceil a/2\rceil
=\lfloor h/2\rfloor$. For $S_t$ with $t\ge2$, the two large
parts have $a=b=t-1$. The constructed order has local bound
$\lceil(t-1)/2\rceil=\lfloor t/2\rfloor$, giving equality in the
lower bound of Nguyen, Scott, and Seymour~\cite[Theorem~13.1]{NSS}.
\end{proof}

\subsection{Exact partition numbers and a necessary condition}

Let $\mathcal S$ consist of the nonempty induced subtournaments of
the tournaments $S_t$.

\begin{proposition}
\label{prop:S-contained}
Every $T\in\mathcal S$ contains a copy of $S_{\tchi(T)}$.
\end{proposition}

\begin{proof}
Induct on $t$ for a nonempty $T\ind S_t$. The case $t=1$ is immediate.
If $T$ lies in one of the three top-level blocks of $S_t$, the claim
follows by induction or from $T=1$. If it meets exactly two blocks,
it is a directed join, and one of the two intersections has chromatic
number $\tchi(T)$. Apply induction to that intersection.

Otherwise $T=\Delta(A,B,1)$ with nonempty $A,B\ind S_{t-1}$.
Write $a=\tchi(A)$ and $b=\tchi(B)$. If $a\ne b$, the larger chromatic
number equals $\tchi(T)$ by Lemma~\ref{lem:cyclic-chromatic}, so induction
in that block suffices. If $a=b$, induction gives a copy of $S_a$ in
each block. Together with the singleton they form $S_{a+1}$, and
$\tchi(T)=a+1$.
\end{proof}

\begin{corollary}[Exact profiles]
\label{cor:S-profiles}
For every $T\in\mathcal S$, $t\ge1$, and $k\ge0$,
\[
 \tchi_k(T)=\min\{\tchi(T),2k+1\},\qquad
 p_k(S_t)=\left\lceil\frac{t}{2k+1}\right\rceil .
\]
\end{corollary}

\begin{proof}
By Theorem~\ref{thm:balanced-S}, every $U\in\mathcal S$ satisfies
$\lchi(U)\ge\lfloor\tchi(U)/2\rfloor$, so
$\tchi_k(T)\le\min\{\tchi(T),2k+1\}$.
If $r$ is this minimum, Proposition~\ref{prop:S-contained}
gives $S_r\ind S_{\tchi(T)}\ind T$.
Since $\lchi(S_r)=\lfloor r/2\rfloor\le k$ and $\tchi(S_r)=r$,
equality follows. Summing the chromatic numbers of the parts of
a partition of $S_t$ gives the lower bound for $p_k(S_t)$.

For the reverse bound, represent $S_t$ by a full binary tree with
$t$ levels. Each node represents one vertex, the singleton in
the recursion at that node. A band of $b$ consecutive levels
induces a directed join of copies of $S_b$. Indeed, each node
on the first level of the band is the root of one such copy, and
arcs between different copies point from left to right at their
first branching ancestor. Thus the band has local chromatic number
$\lfloor b/2\rfloor$. Splitting the $t$ levels into consecutive
bands of at most $2k+1$ levels gives the required partition.
\end{proof}

\begin{corollary}
\label{cor:necessary}
Every member of $\mathcal P$ lies in $\mathcal S$ and has
chromatic number at most three.
\end{corollary}

\begin{proof}
If $H\notin\mathcal S$, then every $S_t$ is $H$-free, while
Corollary~\ref{cor:S-profiles} makes $p_k(S_t)$ unbounded in $t$
for every fixed $k$. Thus $H\notin\mathcal P$. Also, any
tournament containing $S_4$ is excluded from $\mathcal P$ by
Theorem~\ref{thm:counterexample} and heredity. Within $\mathcal S$,
Proposition~\ref{prop:S-contained} and $\tchi(S_4)=4$ show that
containing $S_4$ is equivalent to having chromatic number at least
four.
\end{proof}

\section{Further questions}
\label{sec:questions}

Theorem~\ref{thm:layers} rules out a universal complete-pair theorem
at the threshold four. Chen, van der Holst, and Wang~\cite{CHW}
disproved Conjecture~2.8 of~\cite{NSS} for two prescribed parts.
Their construction allows the two parts to have arbitrarily large
chromatic number while preventing a complete pair of cyclic triangles
with one triangle in each part. When both sides may be chosen freely,
the following question remains.

\begin{question}
Does every tournament of sufficiently large chromatic number contain
a complete pair $(A,B)$ with $\tchi(A),\tchi(B)\ge3$?
\end{question}

For bounded local partitions, Corollary~\ref{cor:necessary} gives two
necessary conditions. Proposition~\ref{thm:sandwich} reduces the
converse to strongly connected tournaments.

\begin{question}
\label{q:partition-class}
If $H$ is a nonempty induced subtournament of some $S_t$ and
$\tchi(H)\le3$, must $H$ belong to $\mathcal P$?
\end{question}

A concrete case left open is whether $\Delta(S_3,C_3,1)$ belongs to
$\mathcal P$.

\begin{question}
\label{q:extraction}
For every $t\ge4$, do there exist an integer $k_t\ge1$ and a constant
$c_t>0$ such that every nonempty $S_t$-free tournament $T$ satisfies
\[
 \tchi_{k_t}(T)\ge c_t\tchi(T)^{1/(t-2)}?
\]
\end{question}

The powers in Theorem~\ref{thm:uniform-tradeoff} rule out every larger
exponent at fixed $k_t$. Lemma~\ref{lem:generic-depth-extraction}
attains this exponent on $\mathcal C_{t-2}$ with $c_t=1$ and a single
local bound independent of $t$. Even a positive exponent for unrestricted
$S_t$-free tournaments would go beyond these results.

\section*{Scope of the Lean verification}

The companion project \texttt{TournamentProofs} uses Lean~4.19.0
and its standard library. The following results have been checked
without additional mathematical assumptions.
\begin{itemize}
\item In \texttt{Permutation.lean}, the proof of
Theorem~\ref{thm:permutation} includes the threshold $h^2$ and the
counterexample $C_6$. The corresponding declarations are
\texttt{unavoidable\_iff}, \texttt{quadratic} and
\texttt{six\_counterexample}.
\item The proof of \texttt{counterexamples\_132} in \texttt{Shift.lean}
combines Theorem~\ref{thm:counterexample} with the shift graphs of
Lemma~\ref{lem:shift}. For each $t\ge4$ and each pair $K,k$, it gives a finite
$S_t$-free tournament with no partition into at most $K$ parts of
local chromatic number at most $k$.
\item The balanced orders, containment and exact profiles
(Theorem~\ref{thm:balanced-S}, Proposition~\ref{prop:S-contained}
and Corollary~\ref{cor:S-profiles}) are proved in
\texttt{Quantitative.lean}. The necessary condition in
Corollary~\ref{cor:necessary} follows in \texttt{Shift.lean}.
Lean also checks the general bounds in
Lemmas~\ref{lem:generic-depth-extraction} and~\ref{lem:cyclic-partition-bound}.
\end{itemize}

The full dichotomy for Conjecture~13.2 uses
\cite[Theorem~12.2]{NSS} as an explicit hypothesis for $t=3$.
For Theorem~\ref{thm:layers}, Lean checks the deductions from the
expansion, sparsity, size and short-cycle hypotheses. The random
construction supplying these hypotheses remains outside the
formalization. For Theorem~\ref{thm:rebel}, the verified arguments
include necessity and the deduction of sufficiency from a finite
sampling estimate. The fixed-point argument and the proof of this
estimate remain to be formalized. Corollary~\ref{cor:dom} and the
positive direction of Theorem~\ref{thm:H} use sufficiency as a
hypothesis. The negative direction of Theorem~\ref{thm:H} still
requires geometric and probabilistic inputs. Coverage of the
quantitative constructions in Section~\ref{sec:extraction} is partial.

The command \texttt{lake build} checks the proofs. Running
\texttt{lake env lean Audit.lean} then checks the dependencies of
the theorem declarations. The only axioms used are propositional
extensionality, classical choice and quotient soundness.
The source and a guide to the declarations are in the authors'
\href{https://github.com/Swang85/tournament-structure-lean/tree/e60cd2c71265a51126d867a810ccaa69de94346e}{private GitHub repository}
(revision \texttt{e60cd2c7}).


\begin{thebibliography}{99}

\bibitem{CHW}
G.~Chen, H.~van der Holst, and S.~Wang,
\emph{High-chromatic tournament parts without a complete pair of cyclic triangles},
preprint (2026), \href{https://arxiv.org/abs/2610.37920}{arXiv:2610.37920}.

\bibitem{CKLST}
M.~Chudnovsky, R.~Kim, C.~Liu, P.~Seymour, and S.~Thomass\'e,
\emph{Domination in tournaments},
J. Combin. Theory Ser. B \textbf{130} (2018), 98--113.

\bibitem{CSS}
M.~Chudnovsky, A.~Scott, and P.~Seymour,
\emph{Excluding pairs of graphs},
J. Combin. Theory Ser. B \textbf{106} (2014), 15--29.
\href{https://doi.org/10.1016/j.jctb.2014.01.001}{doi:10.1016/j.jctb.2014.01.001}.

\bibitem{Dold}
A.~Dold, \emph{Simple proofs of some Borsuk--Ulam results},
Contemp. Math. \textbf{19} (1983), 65--69.

\bibitem{EE}
M.~El-Zahar and P.~Erd\H{o}s,
\emph{On the existence of two non-neighboring subgraphs in a graph},
Combinatorica \textbf{5} (1985), 295--300.

\bibitem{Girao}
A.~Gir\~ao, K.~Hendrey, F.~Illingworth, F.~Lehner, L.~Michel,
M.~Savery, and R.~Steiner,
\emph{Chromatic number is not tournament-local},
J. Combin. Theory Ser. B \textbf{168} (2024), 86--95.
\href{https://doi.org/10.1016/j.jctb.2024.04.005}{doi:10.1016/j.jctb.2024.04.005}.

\bibitem{HLTW}
A.~Harutyunyan, T.-N.~Le, S.~Thomass\'e, and H.~Wu,
\emph{Coloring tournaments: From local to global},
J. Combin. Theory Ser. B \textbf{138} (2019), 166--171.
\href{https://doi.org/10.1016/j.jctb.2019.01.005}{doi:10.1016/j.jctb.2019.01.005}.

\bibitem{KlingelhoeferNewman2024}
F.~Klingelhoefer and A.~Newman,
\emph{Bounding the chromatic number of dense digraphs by arc neighborhoods},
Combinatorica \textbf{44} (2024), 881--895.
\href{https://doi.org/10.1007/s00493-024-00098-z}{doi:10.1007/s00493-024-00098-z}.

\bibitem{Lovasz}
L.~Lov\'asz, \emph{Kneser's conjecture, chromatic number, and homotopy},
J. Combin. Theory Ser. A \textbf{25} (1978), 319--324.
\href{https://doi.org/10.1016/0097-3165(78)90022-5}{doi:10.1016/0097-3165(78)90022-5}.

\bibitem{NSSElZahar}
T.~Nguyen, A.~Scott, and P.~Seymour,
\emph{On a problem of El-Zahar and Erd\H{o}s},
J. Combin. Theory Ser. B \textbf{165} (2024), 211--222.
\href{https://doi.org/10.1016/j.jctb.2023.11.004}{doi:10.1016/j.jctb.2023.11.004}.

\bibitem{NSS}
T.~Nguyen, A.~Scott, and P.~Seymour,
\emph{Some results and problems on tournament structure},
J. Combin. Theory Ser. B \textbf{173} (2025), 146--183.
\href{https://doi.org/10.1016/j.jctb.2025.02.002}{doi:10.1016/j.jctb.2025.02.002}.

\end{thebibliography}
\end{document}